\documentclass[12pt,a4paper]{article}
\usepackage{amsmath,amssymb,amsthm,mathtools}
\usepackage{geometry}
\usepackage{graphicx}
\usepackage{float}
\usepackage{tikz}
\usepackage{makecell}
\usetikzlibrary{arrows.meta,positioning,calc}
\usepackage[normalem]{ulem}
\usepackage{xcolor}
\usepackage{booktabs}
\usepackage{subcaption}
\usepackage{multirow}
\usepackage{enumitem}
\usepackage{hyperref}
\hypersetup{colorlinks=true,linkcolor=black,citecolor=black,urlcolor=black}

\numberwithin{equation}{section}
\newtheorem{theorem}{Theorem}[section]
\newtheorem{lemma}{Lemma}[section]
\newtheorem{definition}{Definition}[section]
\newtheorem{remark}{Remark}[section]
\newtheorem{example}{Example}[section]
\newtheorem{proposition}{Proposition}[section]

\newcommand{\Ccap}{{}^{\mathrm{C}}_0D_t^{\beta}}
\newcommand{\uh}{\hat u}
\newcommand{\fh}{\hat f}
\newcommand{\Lop}{\mathcal{L}}
\newcommand{\Ima}{\operatorname{Im}}
\newcommand{\re}{\operatorname{Re}}

\title{Efficient Spectral Contour Integration via An Improved Sum-of-Exponentials Approximation for Time-Fractional Integro-Differential Equations with Nonsmooth Data\thanks{
		This work was partially supported by the National Natural Science Foundation of China under grants 42450192, Natural Science Basic Research Program of Shaanxi (Program No. 2025JC-YBMS-012).
		}}

\author{
	Lijing Zhao$^{a,b,}$\thanks{E-mail addresses: zhaolj17@nwpu.edu.cn.}
		~~
		Tian Gong$^{a,b,}$\thanks{E-mail addresses: gong\_tian@mail.nwpu.edu.cn.}
	~~
	Rui Zhao$^{a,b,}$\thanks{E-mail addresses: zhaorui\_rrr@mail.nwpu.edu.cn.}
	~~
	Yufeng Nie$^{a,b,}$\thanks{Corresponding author, E-mail addresses: yfnie@nwpu.edu.cn.}
	\\[10pt]
	\small{$^{a}$ Research Center for Computational Science, }\\
	\small{Northwestern Polytechnical University, Xi'an 710129, China
	}\\[5pt]
	\small{$^b$ Xi'an Key Laboratory of Scientific Computation and Applied Statistics,}\\
	\small{Northwestern Polytechnical University, Xi'an 710129, China}\\[5pt]
}
\date{}

\begin{document}
\maketitle

\begin{abstract}
We propose an improved sum-of-exponentials (ISOE) method for solving time-fractional integro-differential equations with nonsmooth initial data or solutions of low regularity. Within the contour integral method (CIM), we combine a new integral representation of power functions with composite Gauss--Legendre quadrature to approximate the Laplace transforms of both power-law kernels by rational functions. As in CIM, we can evaluate the solution independently at each target time without time stepping. Bounds on the truncation and quadrature errors in the power-function approximation guide the choice of the truncation parameter and the number of nodes on each subinterval. For a scalar problem with a nonzero initial value, we show that ISOE removes the frequency-domain singularity induced by the initial value when the Laplace transform of the source is analytic at the origin and $\alpha+\beta<1$. As a neighborhood of the origin shrinks, its contribution to the integral along the upper boundary of the strip decays faster for ISOE than for CIM. In our experiments, the two methods exhibit comparable spectral convergence in time over the range of node counts for which the errors decrease. ISOE attains a given accuracy with fewer contour nodes. In tests with timing data, it also requires less CPU time to solve the frequency-domain linear systems.
\end{abstract}


\section{Introduction}
\label{sec:intro}

Time-fractional integro-differential equations model anomalous diffusion and long-term memory in biological transport, viscoelastic response, and flow through porous media, among other processes~\cite{kilbas2006,gorenflo2009,caputo2000}. For background on fractional derivatives and evolutionary integral equations, see~\cite{kilbas2006,pruss2013}. We consider the initial-boundary value problem
\begin{equation}
\begin{cases}
\Ccap u + Au + \displaystyle\int_0^t \kappa_\alpha(t-s)Au(s)\,\mathrm{d}s = f,
& (x,t)\in \Omega\times(0,T],\\[1mm]
u=0, & (x,t)\in\partial\Omega\times(0,T],\\[1mm]
u(0)=u_0(x), & x\in\Omega,
\end{cases}
\label{eq:model}
\end{equation}
where $\Omega\subset\mathbb{R}^d$ is a bounded domain. We take it to be an interval in one dimension, a convex polygon in two dimensions, or a convex polyhedron in three dimensions.
We assume that $\alpha,\beta\in(0,1)$ and take $A=-\Delta$ to be the negative Laplacian with homogeneous Dirichlet boundary conditions and domain $D(A)=H^2(\Omega)\cap H_0^1(\Omega)$. Here $f$ denotes the source term, $u_0$ the initial datum, and $T>0$ the final time.
For nonsmooth initial data $u_0\in L^2(\Omega)$, we seek a weak solution of~\eqref{eq:model} with the initial condition understood in $L^2(\Omega)$.
When $u$ is absolutely continuous in time, we define the Caputo fractional derivative and the power-law memory kernel, respectively, by
\begin{equation}
\Ccap u(x,t):=\frac{1}{\Gamma(1-\beta)}\int_0^t\frac{\partial u(x,\tau)}{\partial \tau}(t-\tau)^{-\beta}\,\mathrm{d}\tau,
\qquad
\kappa_\alpha(t):=\frac{t^{\alpha-1}}{\Gamma(\alpha)}.
\label{eq:caputo-kernel}
\end{equation}
In~\eqref{eq:model}, the Caputo derivative models subdiffusion, and the memory integral accounts for the influence of past states. Direct evaluation of these two nonlocal terms typically requires work that grows quadratically with the number of time steps and storage that grows linearly~\cite{lubich1986,cuesta2006,stynes2017}. Nonsmooth initial data or limited regularity of the solution can also slow convergence~\cite{jin2016,mustapha2009,wang2021}. Approaches to reducing the computational cost include fast convolution quadrature~\cite{schadle2006}, kernel compression~\cite{baffet2017}, and generalized~\cite{banjai2026,lopez2013} and exponential~\cite{li2022} convolution quadrature. Our goal is to reduce the cost of long-time simulations while maintaining accuracy for data of low regularity.

The contour integral method (CIM) deforms the Bromwich line into a hyperbola and applies the midpoint rule to the resulting inverse Laplace integral~\cite{talbot1979,trefethen2006,weideman2007,lopez2006,mclean2004}. It allows us to evaluate the solution independently at each target time and can achieve spectral accuracy in time even for nonsmooth initial data. Zhao et al.~\cite{zhao2025} combined quadrature on a hyperbolic contour with piecewise linear Galerkin finite elements and derived semidiscrete and fully discrete error estimates. For the homogeneous problem with nonsmooth initial data, the spatial error bound contains the factor $t^{-\beta}\|u_0\|_{L^2(\Omega)}$. For zero initial data and a sufficiently regular source, the bound depends on $\|f(0)\|_{L^2(\Omega)}$ and $\int_0^t\|f'(s)\|_{L^2(\Omega)}\,\mathrm{d}s$. The accuracy of contour quadrature depends in part on the length of the time interval and the behavior of the transformed solution near the origin (Section~\ref{sec:pre}).

A sum-of-exponentials (SOE) approximation replaces a power-law kernel by a finite sum of exponentials~\cite{beylkin2010}. With this approximation, fast convolution algorithms can achieve nearly linear computational cost and logarithmic storage in the number of time steps~\cite{zhu2019,jiang2017,schadle2006}. Related work includes rational approximation~\cite{khristenko2023,trefethen2006}, kernel-independent exponential sums~\cite{gao2022}, and fast evaluation of fractional matrix powers~\cite{duan2026}. Applications range from space-fractional FitzHugh--Nagumo models~\cite{cai2024} to explicit exponential Runge--Kutta methods for semilinear integro-differential equations~\cite{ostermann2023}. Some SOE algorithms rely on recursive time stepping, which makes it difficult to preserve both independent evaluation at each target time and the spectral accuracy of CIM.

To retain both features, we incorporate an improved sum-of-exponentials (ISOE) approximation directly into the frequency-domain formulation of CIM. Starting from an integral representation of power functions, we approximate $z^{\beta-1}$ and $z^{-\alpha}$ by the rational functions $Q_\beta^{n,M}(J,z)$ and $Q_{1-\alpha}^{n,M}(J,z)$ in~\eqref{eq:Q}, respectively. Bounds on the truncation and composite quadrature errors guide our choice of the truncation parameter and the quadrature order on each subinterval.

We review CIM in Section~\ref{sec:pre} and construct ISOE in Section~\ref{sec:isoe}. In Section~\ref{sec:error}, we analyze the kernel approximation errors, explain how to select the quadrature nodes, and compare the two transformed solutions near the origin. Section~\ref{sec:num} compares the methods on a scalar problem and on problems in one and two space dimensions. It also illustrates the use of ISOE for a three-dimensional subdiffusion problem. We summarize our findings in Section~\ref{sec:conclusion}.

\section{The contour integral method and the construction of ISOE}
\label{sec:method}

For the problem posed in Section~\ref{sec:intro}, we first examine how the contour parameters affect the CIM error. We then derive the semidiscrete ISOE scheme.

\subsection{The contour integral method and its limitations}
\label{sec:pre}

Talbot~\cite{talbot1979} introduced the classical contour for numerical inversion of the Laplace transform. Trefethen et al.~\cite{trefethen2006} established a connection between Talbot quadrature and rational approximation. Subsequent studies compared parabolic and hyperbolic contours~\cite{weideman2007} and developed strategies for optimizing the contour~\cite{weideman2006}.
We extend the source term to $t>T$ so that its Laplace transform exists in some right half-plane. Throughout, we use the principal branch $-\pi<\arg z<\pi$ for complex powers. Using the definitions in~\eqref{eq:caputo-kernel}, we take the Laplace transform of~\eqref{eq:model} in the right half-plane of convergence to obtain
\begin{equation}
\uh(z)=\bigl(m(z)I+A\bigr)^{-1}\left(\frac{m(z)}{z}u_0+\frac{m(z)}{z^\beta}\fh(z)\right),
\qquad
m(z):=\frac{z^{\alpha+\beta}}{z^\alpha+1}.
\label{eq:laplace-solution}
\end{equation}

If $\uh$ is analytic throughout the region swept out by the deformation and the integrals over the connecting arcs vanish at infinity, we can deform the Bromwich line in the inverse Laplace integral into a hyperbolic contour $\Gamma$.

\begin{figure}[H]
\centering
\begin{minipage}[c]{0.48\textwidth}
\centering
\includegraphics[height=5.2cm,keepaspectratio]{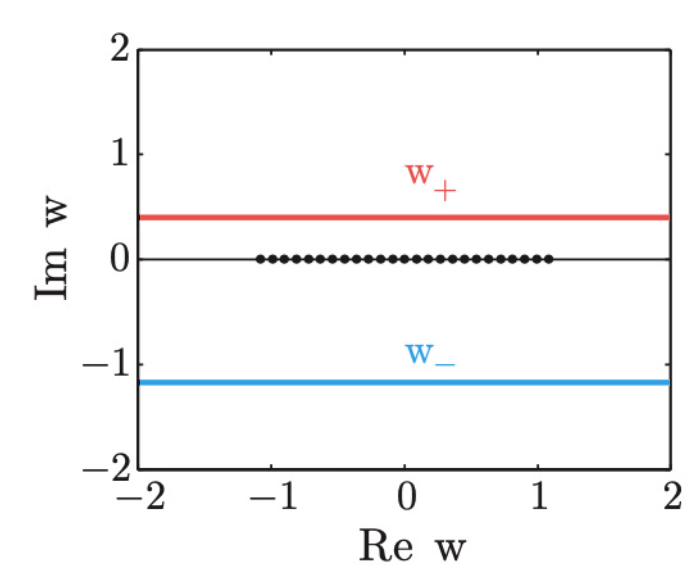}
\end{minipage}
\hfill
\begin{minipage}[c]{0.48\textwidth}
\centering
\includegraphics[height=5.2cm,keepaspectratio]{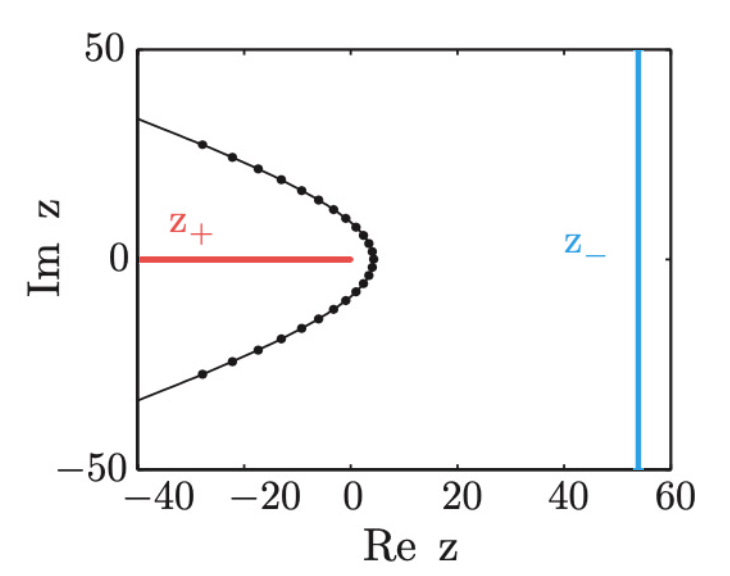}
\end{minipage}
\caption{Hyperbolic contour parameterization in the $w$-plane (left) and $z$-plane (right).}
\label{fig:wz}
\end{figure}

We parameterize the left branch $\Gamma$ of the hyperbola by
\begin{equation}
\begin{aligned}
z(w)&:=\mu\bigl(1+\sin(\mathrm{i}w-\theta)\bigr),\qquad
w:=\nu+\mathrm{i}c,\quad \nu\in\mathbb{R},\\
K_{\tilde c}&:=\Bigl\{\nu+\mathrm{i}c\ \big|\ \nu\in\mathbb{R},\ |c|\le\tilde c\Bigr\},\qquad
c_*:=\frac{\pi}{2}-\theta .
\end{aligned}
\label{eq:contour}
\end{equation}
Here $\mu>0$ and $0<\theta<\pi/2$. We apply the quadrature rule on the real axis $w=\nu$ and use the imaginary shift $c$ in the error analysis. The parameter $\tilde c$ is the half-width of the symmetric strip. At $c=c_*$, the image $z(\nu+\mathrm{i}c_*)=\mu(1-\cosh\nu)$ lies on the nonpositive real axis, as shown in Fig.~\ref{fig:wz}. Thus $c_*$ is the critical height of the upper boundary for this choice of branch. The analyticity of the solution and its decay at infinity further restrict the width of the strip.

Following the sectorial inversion framework of~\cite{lopez2006}, we write $s=\alpha+\beta$. As in~\cite[Lemma~2 and Remark~2]{zhao2025}, we assume that $0<\varepsilon_c<1$ and $\varepsilon_c<s<2-\varepsilon_c$. We choose $0<\theta<\varepsilon_c\pi/(2s)$ and
\[
0<\tilde c<\min\left\{\theta,\frac{\varepsilon_c\pi}{2(\alpha+\beta)}-\theta,c_*\right\}.
\]
With these choices, $z(K_{\tilde c})$ lies in the sector $\Sigma=\{z\ne0:|\arg z|<\pi/2+\varepsilon_c\pi/(2s)\}$, and $(m(z)I+A)^{-1}$ exists throughout $\Sigma$. We assume that $\fh$ is analytic and bounded in a domain $S\subseteq\Sigma$ that contains the contour and the region of deformation and satisfies $z(K_{\tilde c})\subset S$. For real data, the identities $z(-\nu)=\overline{z(\nu)}$ and $z'(-\nu)=-\overline{z'(\nu)}$, together with the conjugate symmetry of the transformed solution, allow us to pair the $2N$ midpoints on the real axis. It therefore suffices to evaluate the transformed solution at the $N$ nodes on the upper half of the contour. The midpoint rule then gives

\begin{equation}
u_N(t)=\frac{\tau}{\pi}\Ima\left(\sum_{k=0}^{N-1}\mathrm{e}^{z(w_k)t}\uh\bigl(z(w_k)\bigr)z'(w_k)\right),
\qquad w_k:=\Bigl(k+\tfrac12\Bigr)\tau .
\label{eq:cim}
\end{equation}
On the horizontal line $w=\nu+\mathrm{i}c$, we write the integrand of the inverse Laplace integral as
\begin{equation}
g(w,t):=\frac{1}{2\pi\mathrm{i}}\,\mathrm{e}^{z(w)t}\uh\bigl(z(w)\bigr)z'(w),
\label{eq:g}
\end{equation}
where $\re z(w)=\mu[1-\sin(\theta+c)\cosh\nu]$. For $|c|\le\tilde c$, we have $\sin(\theta+c)>0$. Together with the frequency-domain estimates below, this shows that for each fixed $t>0$, the integrand $g(w,t)$ decays doubly exponentially as $|\nu|\to\infty$.

Under these analyticity and decay conditions, the approximation in~\eqref{eq:cim} can converge exponentially in $N$ even for nonsmooth initial data~\cite{lopez2006,mclean2004}. We can evaluate the solution at different times independently and in parallel, without accumulating history terms. Applications include fractional diffusion and transport~\cite{ma2023,zhao2025}, the Black--Scholes and Heston equations~\cite{inthehout2011}, and the Feynman--Kac equation~\cite{ma2023b}. Generalized convolution quadrature~\cite{banjai2026} also works in the Laplace domain. Over long time intervals, the constants in the error bound and the domain of analyticity become particularly important.

\textbf{Error estimates over long time intervals.} Let $t\in[t_0,\Lambda t_0]$, where $t_0>0$ and $\Lambda\ge1$. To bound the contribution of the source term, we further assume that
\[
 F_\beta:=\sup_{z\in S}|z|^{1-\beta}\|\fh(z)\|_{L^2(\Omega)}<\infty .
\]
Combining~\eqref{eq:laplace-solution} with the resolvent estimate in~\cite[Lemma~2]{zhao2025} yields $|z|\|\uh(z)\|_{L^2(\Omega)}\le C(\|u_0\|_{L^2(\Omega)}+F_\beta)$.
Following the argument in~\cite[Theorem~2]{zhao2025} and choosing the parameters as in~\eqref{eq:cim-param}, we obtain the uniform error estimate
\begin{equation}
\|u(t)-u_N(t)\|_{L^2(\Omega)}
\le C\varphi(\theta,\tilde c)L\!\bigl(\mu t_0\sin(\theta-\tilde c)\bigr)
\Bigl(\|u_0\|_{L^2(\Omega)}+F_\beta\Bigr)
\frac{\mathrm{e}^{\mu\Lambda t_0}}{\mathrm{e}^{2\pi\tilde c/\tau}-1},
\label{eq:cim-error}
\end{equation}
where $\varphi(\theta,\tilde c):=\sqrt{\frac{1+\sin(\theta+\tilde c)}{1-\sin(\theta+\tilde c)}}$ is a geometric factor and $L(x):=1+\bigl|\ln(1-\mathrm{e}^{-x})\bigr|$. To balance the truncation and discretization errors, we choose
\begin{equation}
\mu:=\frac{2\pi\tilde c\,N(1-\eta)}{\Lambda t_0 P(\eta)},\qquad
\tau:=\frac{P(\eta)}{N},\qquad
P(\eta):=\operatorname{arcosh}\frac{\Lambda}{(1-\eta)\sin(\theta-\tilde c)},
\label{eq:cim-param}
\end{equation}
where $\eta\in(0,1)$ and $\tau$ is the spacing between consecutive nodes. These choices give $\mu t_0\sin(\theta-\tilde c)\cosh(N\tau)=2\pi\tilde c/\tau$. Substituting~\eqref{eq:cim-param} into~\eqref{eq:cim-error} yields $\|u(t)-u_N(t)\|_{L^2(\Omega)}=\mathcal O(\mathrm{e}^{-C_\Lambda N})$, where $C_\Lambda=2\pi\tilde c\eta/P(\eta)=\mathcal O(1/\ln\Lambda)$ as $\Lambda\to\infty$. Thus, as $\Lambda$ grows, we generally need to increase the number of nodes $N$ to maintain a given accuracy. Approaches to this difficulty include solving the problem on successive subintervals~\cite{lopez2006} and using barycentric Lagrange interpolation~\cite{ma2023,berrut2004}.

\textbf{Singular behavior near the origin and width of the strip of analyticity.} The contour quadrature error has two components. The infinite midpoint rule introduces a discretization error $\mathrm{DE}$, and omitting the tails of the resulting sum introduces a truncation error $\mathrm{TE}$. For the integrand $g$ in~\eqref{eq:g}, set
\[
 M(c,t):=\int_{\mathbb R}\|g(\nu+\mathrm{i}c,t)\|_{L^2(\Omega)}\,\mathrm{d}\nu,
 \qquad M_{\rm sym}(a,t):=M(a,t)+M(-a,t).
\]
In the symmetric strip defined above, we apply the error estimate for the trapezoidal rule on the real line~\cite[Section~5]{trefethen2014}. Shifting the nodes to the midpoints introduces only a phase factor of modulus $1$. We thus obtain
\begin{equation}
\mathrm{DE}\le\frac{M_{\rm sym}(\tilde c,t)}{\mathrm{e}^{2\pi\tilde c/\tau}-1},
\qquad
\mathrm{TE}\le 2\tau\sum_{k=N}^{\infty}\|g((k+1/2)\tau,t)\|_{L^2(\Omega)}.
\label{eq:M}
\end{equation}
The half-width $\tilde c$ in~\eqref{eq:M} must be less than $c_*$. As the upper boundary of the strip approaches this critical height, its image approaches the origin near $\nu=0$. We examine how the rational approximations in ISOE affect the contribution of this neighborhood to the upper boundary integral. A full error analysis would be needed to assess their combined effect on the singular behavior and the long-time error.

\subsection{The ISOE method}
\label{sec:isoe}

To derive ISOE, we first approximate the power function (Section~\ref{sec:power-rep}). We then take the Laplace transforms of the two approximate kernels (Section~\ref{sec:laplace-kernels}) and use them to construct the semidiscrete scheme (Section~\ref{sec:time-discretization}).

\subsubsection{A new integral representation of power functions}
\label{sec:power-rep}

We start from the following integral representation of $r^{-\upsilon}$ for $r>0$ and $\upsilon>0$.
\begin{equation}
	r^{-\upsilon}
	= \frac{1}{\Gamma(\upsilon)}
	\int_{-\infty}^{+\infty}
	\mathrm{e}^{-r\mathrm{e}^{t}+\upsilon t}\,\mathrm{d}t.
	\label{eq:power_integral}
\end{equation}
To obtain this representation, we substitute $s=ry$ and then $y=\mathrm{e}^t$ into the defining integral $\Gamma(\upsilon)=\int_0^\infty s^{\upsilon-1}\mathrm{e}^{-s}\,\mathrm{d}s$. The integrand in~\eqref{eq:power_integral} decays doubly exponentially as $t\to+\infty$ but only exponentially as $t\to-\infty$. To accelerate the decay of the left tail and reduce the truncation error, we combine a power substitution with repeated integration by parts.

\begin{proposition}\label{prop:power-ibp}
Let $r>0$ and $\upsilon>0$, and let $n$ and $M$ be positive integers. Then
\begin{equation}
r^{-\upsilon}=B_\upsilon^{M}(r)+\int_0^{+\infty} n x^{n-1} A_\upsilon^{n,M}(x,r)\,\mathrm{d}x ,
\label{eq:power-ibp}
\end{equation}
where
\begin{equation}
A_\upsilon^{n,M}(x,r):=
\frac{r^{M}\mathrm{e}^{-re^{-x^n}-(\upsilon+M)x^n}}{\Gamma(\upsilon+M)}
+\frac{\mathrm{e}^{\upsilon x^n-re^{x^n}}}{\Gamma(\upsilon)},\qquad
B_\upsilon^{M}(r):= \mathrm{e}^{-r}\sum_{m=0}^{M-1}\frac{r^{m}}{\Gamma(\upsilon+m+1)} .
\label{eq:A-B}
\end{equation}
\end{proposition}

\begin{proof}
We split the integral in~\eqref{eq:power_integral} at $t=0$ and set $t=x^n$ on the positive half-axis and $t=-x^n$ on the negative half-axis. Reversing the limits in the second integral gives $r^{-\upsilon}=\mathcal I_++\mathcal I_-$, where
\[
 \mathcal I_\pm=\frac1{\Gamma(\upsilon)}
 \int_0^\infty nx^{n-1}\exp\!\left(\pm\upsilon x^n-r\mathrm e^{\pm x^n}\right)\,\mathrm dx .
\]
To treat the slower tail in $\mathcal I_-$, we set $y=\mathrm e^{-x^n}$ and obtain
\begin{equation}
\mathcal I_-=\frac{1}{\Gamma(\upsilon)}\int_0^1 y^{\upsilon-1}\mathrm{e}^{-ry}\,\mathrm{d}y .
\label{eq:I2}
\end{equation}
Integrating~\eqref{eq:I2} by parts and using the recurrence $\Gamma(\upsilon+1)=\upsilon\Gamma(\upsilon)$, we obtain
\[
 \mathcal I_-=\frac{\mathrm e^{-r}}{\Gamma(\upsilon+1)}
 +\frac{r}{\Gamma(\upsilon+1)}\int_0^1 y^\upsilon\mathrm e^{-ry}\,\mathrm dy.
\]
The second term has the same form as~\eqref{eq:I2}, with $\upsilon$ replaced by $\upsilon+1$ and an additional factor of $r$. After a total of $M$ integrations by parts, we obtain
\begin{equation*}
\mathcal I_-=\mathrm{e}^{-r}\sum_{m=0}^{M-1}\frac{r^m}{\Gamma(\upsilon+m+1)}
+\frac{r^M}{\Gamma(\upsilon+M)}\int_0^1 y^{\upsilon+M-1}\mathrm{e}^{-ry}\,\mathrm{d}y .
\end{equation*}
Substituting $y=\mathrm e^{-x^n}$ back into the remainder and adding $\mathcal I_+$ yields~\eqref{eq:power-ibp}, with the two functions defined in~\eqref{eq:A-B}.
\end{proof}
To discretize the integral in Proposition~\ref{prop:power-ibp}, we truncate it at $2^J$ and divide $[0,2^J]$ into the subintervals $I_0=[0,1]$ and $I_j=[2^{j-1},2^j]$ for $1\le j\le J$. We apply an $n_j$-point Gauss--Legendre rule on each $I_j$. With $\mathbf n=(n_0,\ldots,n_J)$, we define
\[
\begin{aligned}
H_\upsilon^{n,M}(x,r)&:=n x^{n-1}A_\upsilon^{n,M}(x,r),\\
\delta_j(r)&:=\int_{I_j}H_\upsilon^{n,M}(x,r)\,\mathrm{d}x
-\sum_{i=1}^{n_j}H_\upsilon^{n,M}(x_{j,i},r)\omega_{j,i},\\
R_J(r)&:=\int_{2^J}^{+\infty}H_\upsilon^{n,M}(x,r)\,\mathrm{d}x.
\end{aligned}
\]
Here $\delta_j(r)$ is the signed quadrature error on $I_j$, and $E_j=|\delta_j(r)|$ denotes its magnitude. Combining the truncation and quadrature errors in $\mathcal E_\upsilon^{J,\mathbf n}(r):=R_J(r)+\sum_{j=0}^{J}\delta_j(r)$, we obtain the exact decomposition
\begin{equation}
r^{-\upsilon}=
B_\upsilon^{M}(r)+
\sum_{j=0}^{J}\sum_{i=1}^{n_j}
n x_{j,i}^{n-1}\omega_{j,i}A_\upsilon^{n,M}(x_{j,i},r)
+\mathcal E_\upsilon^{J,\mathbf n}(r),
\label{eq:isoe-approx}
\end{equation}
where $x_{j,i}$ and $\omega_{j,i}$ are the nodes and weights, respectively, obtained by mapping the standard Gauss--Legendre rule $\{x_i^e,\omega_i^e\}_{i=1}^{n_j}$ from $[-1,1]$ to $I_j$.

For a fixed $r>0$, suppose that $R_J(r)<\varepsilon$ and $E_j<\varepsilon$ on every subinterval. Then
\[
 |\mathcal E_\upsilon^{J,\mathbf n}(r)|\le R_J(r)+\sum_{j=0}^J E_j<(J+2)\varepsilon.
\]
To obtain a uniform estimate over a range of $r$ values, we need uniform bounds on the individual errors over that range.

\subsubsection{Approximating the Laplace transforms of the two nonlocal operators}
\label{sec:laplace-kernels}

We now apply the ISOE approximation to both nonlocal kernels and take the Laplace transform of each term. The identities $\Lop\{t^{m}\mathrm{e}^{-at}\}=\Gamma(m+1)/(z+a)^{m+1}$ and $\Lop\{\mathrm{e}^{-at}\}=1/(z+a)$ give
\begin{equation}
\begin{aligned}
\Lop\{A_\upsilon^{n,M}(x,t)\}
&=\frac{\mathrm{e}^{\upsilon x^n}}{(z+\mathrm{e}^{x^n})\Gamma(\upsilon)}
 +\frac{\Gamma(M+1)\mathrm{e}^{-(\upsilon+M)x^n}}{(z+\mathrm{e}^{-x^n})^{M+1}\Gamma(\upsilon+M)},\\[1mm]
\Lop\{B_\upsilon^{M}(t)\}
&=\sum_{m=0}^{M-1}\frac{\Gamma(m+1)}{(z+1)^{m+1}\Gamma(\upsilon+m+1)} .
\end{aligned}
\label{eq:laplace-A-B}
\end{equation}
These transforms lead to the rational approximation
{\small
\begin{equation}
\begin{aligned}
Q_\upsilon^{n,M}(J,z):={}&
\frac{1}{\Gamma(1-\upsilon)}\Biggl\{
\sum_{m=0}^{M-1}\frac{\Gamma(m+1)}{(z+1)^{m+1}\Gamma(\upsilon+m+1)}
+\sum_{j=0}^{J}\sum_{i=1}^{n_j} n x_{j,i}^{n-1}\omega_{j,i}
\biggl[
\frac{\mathrm{e}^{\upsilon x_{j,i}^{n}}}{(z+\mathrm{e}^{x_{j,i}^{n}})\Gamma(\upsilon)}
\\[1mm] & \hphantom{\sum_{j=0}^{J}\sum_{i=1}^{n_j} n x_{j,i}^{n-1}\omega_{j,i}\Biggl[}
+\frac{\Gamma(M+1)\mathrm{e}^{-(\upsilon+M)x_{j,i}^{n}}}{(z+\mathrm{e}^{-x_{j,i}^{n}})^{M+1}\Gamma(\upsilon+M)}
\biggr]\Biggr\} .
\end{aligned}
\label{eq:Q}
\end{equation}
}

\begin{theorem}
\label{thm:laplace-approx}
Let $0<\alpha,\beta<1$. Assume that $u$ is absolutely continuous on every interval $[0,T]$, that $u(0)=u_0$, and that the Laplace transforms of $u$ and $u^\prime$ converge absolutely in some right half-plane. Define $\rho_\upsilon(t):=\mathcal E_\upsilon^{J,\mathbf n}(t)/\Gamma(1-\upsilon)$ and $\widehat\rho_\upsilon(z):=\Lop\{\rho_\upsilon\}(z)$. In the common right half-plane of absolute convergence, the Laplace transforms of the Caputo derivative and the power-law memory convolution admit the exact decompositions
\begin{equation}
\Lop\bigl\{\Ccap u(t)\bigr\}
=\bigl(z\uh(z)-u_0\bigr)\left[Q_\beta^{n,M}(J,z)+\widehat\rho_\beta(z)\right],
\label{eq:caputo-approx}
\end{equation}
\begin{equation}
\Lop\left\{\int_0^t\kappa_\alpha(t-s)u(s)\,\mathrm{d}s\right\}
=\uh(z)\left[Q_{1-\alpha}^{n,M}(J,z)+\widehat\rho_{1-\alpha}(z)\right].
\label{eq:kernel-approx}
\end{equation}
Here $Q_\upsilon^{n,M}(J,z)$ is the Laplace transform of the finite-sum approximation to the kernel. This rational function has poles at $z=-1$, $z=-\mathrm{e}^{x_{j,i}^n}$, and $z=-\mathrm{e}^{-x_{j,i}^n}$, all on the negative real axis. It is analytic elsewhere and bounded on every compact set at a positive distance from the poles.
\end{theorem}

\begin{proof}
For $0<\upsilon<1$, let $q_\upsilon^{J,\mathbf n}$ denote the finite sum in~\eqref{eq:isoe-approx} divided by $\Gamma(1-\upsilon)$. We can then write the kernel as
\[
 \frac{t^{-\upsilon}}{\Gamma(1-\upsilon)}
 = q_\upsilon^{J,\mathbf n}(t)+\rho_\upsilon(t).
\]
Taking the Laplace transform term by term and using~\eqref{eq:laplace-A-B}, we obtain
\[
z^{\upsilon-1}=Q_\upsilon^{n,M}(J,z)+\widehat\rho_\upsilon(z),
\]
where $Q_\upsilon^{n,M}(J,z)=\Lop\{q_\upsilon^{J,\mathbf n}\}(z)$. For $\upsilon=\beta$, we convolve the kernel with $u'$ and use $\Lop\{u'\}=z\uh-u_0$ to obtain~\eqref{eq:caputo-approx}. For $\upsilon=1-\alpha$, the kernel is $\kappa_\alpha$, and convolution with $u$ gives~\eqref{eq:kernel-approx}. The locations of the poles follow directly from~\eqref{eq:Q}. Continuity implies boundedness on compact sets that avoid these poles. At $z=0$, every summand is finite and positive, so $0<Q_\upsilon^{n,M}(J,0)<\infty$.
\end{proof}

\subsubsection{The semidiscrete ISOE scheme in time}
\label{sec:time-discretization}

We replace $u$ by $Au$ in~\eqref{eq:kernel-approx} and substitute the resulting identity and~\eqref{eq:caputo-approx} into the Laplace transform of~\eqref{eq:model}. Neglecting the two kernel residuals gives the frequency-domain approximation
\begin{equation}
\uh_{\mathrm{ISOE}}(z):=
\Bigl(zQ_\beta^{n,M}(J,z)I+A+AQ_{1-\alpha}^{n,M}(J,z)\Bigr)^{-1}
\Bigl(\fh(z)+u_0 Q_\beta^{n,M}(J,z)\Bigr) .
\label{eq:isoe-freq}
\end{equation}
Assume that the inverse in~\eqref{eq:isoe-freq} exists at every contour node $z_k=z(w_k)$. Applying the midpoint rule~\eqref{eq:cim} then yields the semidiscrete scheme
\begin{equation}
u_N^{\mathrm{ISOE}}(t)=\frac{\tau}{\pi}\Ima\left(
\sum_{k=0}^{N-1}\mathrm{e}^{z(w_k)t}\uh_{\mathrm{ISOE}}\bigl(z(w_k)\bigr)z'(w_k)
\right) .
\label{eq:isoe-semi}
\end{equation}
For comparison, we rewrite the CIM solution in~\eqref{eq:laplace-solution} as
\begin{equation}
\uh_{\mathrm{CIM}}(z):=\bigl(z^\beta I+A+Az^{-\alpha}\bigr)^{-1}
\bigl(\fh(z)+u_0z^{\beta-1}\bigr) .
\label{eq:cim-freq}
\end{equation}
By Theorem~\ref{thm:laplace-approx}, we have $\widehat\rho_\upsilon(z)=z^{\upsilon-1}-Q_\upsilon^{n,M}(J,z)$ in the right half-plane of convergence. The right-hand side extends the residual to $\mathbb C\setminus(-\infty,0]$. In particular,
\begin{equation}
Q_\beta^{n,M}(J,z)=z^{\beta-1}-\widehat\rho_\beta(z),\qquad
zQ_\beta^{n,M}(J,z)=z^\beta-z\widehat\rho_\beta(z).
\label{eq:Q-relation}
\end{equation}

\noindent\textbf{Remark.}
Fix the parameters of the kernel approximation. By~\eqref{eq:Q-relation} and the boundedness of $Q_\beta^{n,M}(J,z)$ at the origin, we have $\lim_{z\to0}z\widehat\rho_\beta(z)=0$. Consequently, for any fixed $\varepsilon>0$ and all sufficiently small positive real $z$, we have $|\widehat\rho_\beta(z)|\le (J+2)\varepsilon/z$.

We discretize in space by the Galerkin method on a piecewise linear finite element space $V_h\subset H_0^1(\Omega)$ with homogeneous boundary conditions~\cite{chen1998}. Let $P_h$ be the $L^2$-orthogonal projection onto $V_h$ and $A_h$ the discrete negative Laplacian. To obtain the ISOE--FEM scheme, we replace $A,u_0,\fh$ in~\eqref{eq:isoe-freq} by $A_h,P_hu_0,P_h\fh$, respectively, and apply~\eqref{eq:isoe-semi}. For $f=0$ and $u_0\in L^2(\Omega)$, consider a prescribed time interval on which $t\ge t_0>0$. Under the assumptions of~\cite[Theorem~3]{zhao2025}, the CIM--FEM error on this interval is $\mathcal O(h^2+\mathrm{e}^{-CN})$. To estimate the ISOE--FEM error, we must also control the perturbation introduced by approximating the two kernels.

\begin{figure}[htbp]
\centering
\begin{subfigure}[b]{0.46\textwidth}
\centering
\includegraphics[width=\linewidth]{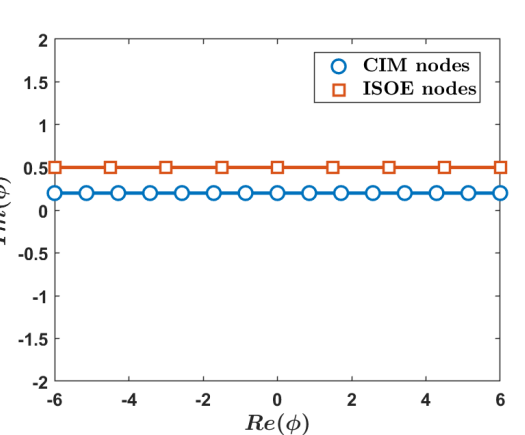}
\caption{Discrete nodes in the $w$-plane.}
\label{fig:nodes-w}
\end{subfigure}
\hfill
\begin{subfigure}[b]{0.46\textwidth}
\centering
\includegraphics[width=\linewidth]{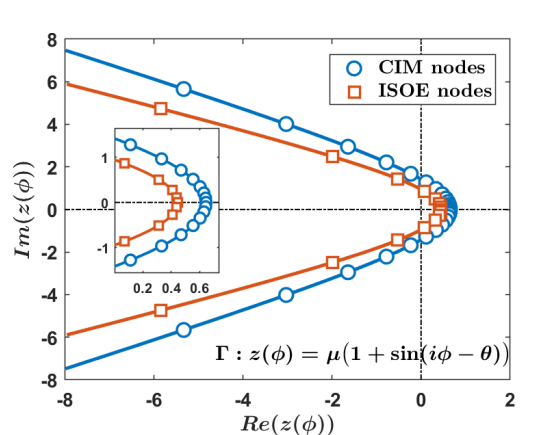}
\caption{Discrete nodes in the $z$-plane. The inset magnifies the neighborhood of the origin.}
\label{fig:nodes-z}
\end{subfigure}
\caption{The $N$ contour nodes of CIM and ISOE.}
\label{fig:nodes}
\end{figure}

Figures~\ref{fig:nodes}\subref{fig:nodes-w} and~\ref{fig:nodes}\subref{fig:nodes-z} show the quadrature nodes in the $w$- and $z$-planes, respectively. For the parameter values shown, the ISOE nodes are much less concentrated than the CIM nodes near the origin on the contour~\eqref{eq:contour}.

\section{Error estimates and adaptive node selection}
\label{sec:error}

Fix $r,\upsilon>0$ and positive integers $n,M$, and write $H(x):=H_\upsilon^{n,M}(x,r)$. By~\eqref{eq:isoe-approx} in Section~\ref{sec:method}, the absolute error is bounded by $R_J+\sum_{j=0}^J E_j$, where $R_J=\int_{2^J}^\infty H(x)\,\mathrm dx$. We estimate the truncation and quadrature errors to guide the choice of ISOE parameters. We then study the transformed solutions near the origin.

\subsection{Truncation error}
\label{sec:truncation}

\begin{lemma}[Decay of the integrand]
\label{lem:H-decay}
There exists a threshold $X>0$, depending on $r,\upsilon,M,n$, such that for every $x\ge X$ the integrand $H(x)=n x^{n-1}A_\upsilon^{n,M}(x,r)$ satisfies
\begin{equation}
0\le H(x)\le \frac{2r^{M}n x^{n-1}}{\Gamma(\upsilon+M)}\,\mathrm{e}^{-(\upsilon+M)x^n} .
\label{eq:H-decay}
\end{equation}
\end{lemma}

\begin{proof}
The inequality $\mathrm e^{-r\mathrm e^{-x^n}}\le1$ bounds the first term of $A_\upsilon^{n,M}$ in~\eqref{eq:A-B} by $r^M\mathrm e^{-(\upsilon+M)x^n}/\Gamma(\upsilon+M)$. For sufficiently large $x$, the same bound holds for the second term because
$\exp((2\upsilon+M)x^n-r\mathrm e^{x^n})\to0$.
Adding the two estimates and multiplying by $nx^{n-1}$ yields~\eqref{eq:H-decay}.
\end{proof}
The threshold in Lemma~\ref{lem:H-decay} is not unique. For a given $J$, if~\eqref{eq:H-decay} holds for all $x\ge 2^J$, we may take $X=2^J$.
\begin{theorem}[Truncation error]\label{thm:truncation}
Let $\varepsilon>0$ be the prescribed tolerance. Choose a positive integer $J$ such that $2^J\geq X$, where $X$ is a threshold from Lemma~\ref{lem:H-decay}. Then the truncation error in the ISOE approximation of the power function satisfies
	\begin{equation}
		R_J \leq C_R\mathrm{e}^{-(\upsilon+M)2^{Jn}},
		\qquad
		C_R:=\frac{2r^M}{\Gamma(\upsilon+M+1)}.
		\label{eq:truncation_error}
	\end{equation}
In particular, if $0<\varepsilon<C_R$, we can ensure $R_J\leq\varepsilon$ by choosing
	\begin{equation}
		J=\max\left\{
		1,\,
		\left\lceil\frac{\ln X}{\ln 2}\right\rceil,\,
		\left\lceil
		\frac{1}{n\ln 2}
		\ln\left(
		\frac{\ln C_R-\ln\varepsilon}{\upsilon+M}
		\right)
		\right\rceil
		\right\}.
		\label{eq:truncation_J}
	\end{equation}
If $\varepsilon\geq C_R$, any positive integer $J$ with $2^J\geq X$ guarantees $R_J\leq\varepsilon$.
\end{theorem}

\begin{proof}
Since $2^J\ge X$, we can integrate~\eqref{eq:H-decay} over the entire tail. The substitution $s=x^n$ gives
\[
 R_J\le\frac{2r^M}{\Gamma(\upsilon+M)}
 \int_{2^{Jn}}^\infty\mathrm e^{-(\upsilon+M)s}\,\mathrm ds
 = C_R\mathrm e^{-(\upsilon+M)2^{Jn}},
\]
where the last equality follows from the gamma recurrence. This proves~\eqref{eq:truncation_error}. For $0<\varepsilon<C_R$, the upper bound is at most $\varepsilon$ provided that
\[
 2^{Jn}\ge\frac{\ln C_R-\ln\varepsilon}{\upsilon+M}.
\]
Taking logarithms and imposing $J\ge1$ and $2^J\ge X$, we obtain~\eqref{eq:truncation_J} after rounding up. For $\varepsilon\ge C_R$, the bound $R_J\le C_R$ suffices.
\end{proof}

\subsection{Discretization error}
\label{sec:quadrature}

Once $J$ controls the tail, we can estimate the remaining error on each subinterval using Gauss--Legendre quadrature bounds on Bernstein ellipses.

\begin{definition}[Bernstein ellipse~\cite{chawla1968}]
\label{def:ellipse}
The Bernstein ellipse with foci $z=\pm1$ and parameter $\rho>1$ is the curve $L_\rho:=\{z=A(\rho)\cos\varsigma+\mathrm{i}B(\rho)\sin\varsigma\ |\ \varsigma\in[0,2\pi]\}$, where $A(\rho):=\frac12(\rho+\rho^{-1})$ and $B(\rho):=\frac12(\rho-\rho^{-1})$ are the lengths of the horizontal and vertical semiaxes, respectively.
\end{definition}

Definition~\ref{def:ellipse} gives $A^2-B^2=1$ and $A+B=\rho$. Thus $\rho$, the sum of the semiaxis lengths, determines the size and flatness of each confocal ellipse. As $\rho\to1^+$, we have $A\to1$ and $B\sim\rho-1$, so the ellipse shrinks to $[-1,1]$.

\begin{lemma}[Gauss--Legendre quadrature error
	\cite{petras1995,moczurad2016}]
	\label{lem:Gauss_Legendre_error}
Suppose that $\Psi$ is real-valued on $[-1,1]$ and admits a single-valued analytic continuation to $L_\rho$ and its interior for some $\rho>1$. Set $M_e(\rho):=\max_{z\in L_\rho}|\Psi(z)|$. Then, for every positive integer $n_j$,
	\begin{equation}
			\left|
			\int_{-1}^{1}\Psi(s)\,\mathrm{d}s
			-\sum_{i=1}^{n_j}\Psi(x_i^e)\omega_i^e
			\right|\leq
			\frac{4M_e(\rho)}{\rho^{2n_j}}
			\left(
			1+\frac{3}{2n_j\rho^2}
			+\frac{4}{\rho^{n_j+1}}
			\right) \leq
			\frac{26M_e(\rho)}{\rho^{2n_j}},
		\label{eq:Gauss_Legendre_error}
	\end{equation}
where $\{x_i^e,\omega_i^e\}_{i=1}^{n_j}$ denotes the set of Gauss--Legendre nodes and weights on $[-1,1]$.
\end{lemma}

For fixed $\rho>1$, the bound in~\eqref{eq:Gauss_Legendre_error} decays exponentially with $n_j$. The constant $26$ is independent of $n_j$ and $\rho$, whereas $M_e(\rho)$ depends on the ellipse. We must therefore balance the growth of the maximum modulus against the decay of $\rho^{-2n_j}$.

\begin{lemma}[Analyticity of the integrand]\label{lem:entire}
The integrand $H$ extends to the entire function $H(z)=nz^{n-1}A_\upsilon^{n,M}(z,r)$.
\end{lemma}

\begin{proof}
Since $n$ is a positive integer, both $z^n$ and $nz^{n-1}$ are polynomials. By~\eqref{eq:A-B}, $H$ is a finite combination of these polynomials and exponentials under addition, multiplication, and composition. All three operations preserve analyticity on $\mathbb C$.
\end{proof}

By Lemma~\ref{lem:entire}, $H$ remains entire under an affine change of variables. This allows us to apply Lemma~\ref{lem:Gauss_Legendre_error} on each subinterval separately.

\begin{lemma}[Affine map from the standard interval]\label{lem:affine}
For $j=1,\dots,J$, the affine transformation
\begin{equation}
x=w_j(s):=2^{j-2}s+3\cdot2^{j-2},\qquad s\in[-1,1],
\label{eq:affine}
\end{equation}
maps $[-1,1]$ onto $[2^{j-1},2^j]$. The transformed nodes and weights are $x_{j,i}=w_j(x_i^e)$ and $\omega_{j,i}=2^{j-2}\omega_i^e$, respectively. With $\Psi_j(s)=H(w_j(s))$, the local quadrature error is
\begin{equation}
E_j:=\left|\int_{2^{j-1}}^{2^j}H(x)\,\mathrm{d}x-\sum_{i=1}^{n_j}H(x_{j,i})\omega_{j,i}\right|
=2^{j-2}\left|\int_{-1}^{1}\Psi_j(s)\,\mathrm{d}s-\sum_{i=1}^{n_j}\Psi_j(x_i^e)\omega_i^e\right|.
\label{eq:Ej}
\end{equation}
\end{lemma}

\begin{proof}
The map~\eqref{eq:affine} sends $-1$ and $1$ to $2^{j-1}$ and $2^j$, respectively. Its constant derivative $2^{j-2}$ scales both the integral and the quadrature weights, so taking the absolute difference gives~\eqref{eq:Ej}. On $I_0$, the analogous map $w_0(s)=(s+1)/2$ yields $x_{0,i}=w_0(x_i^e)$ and $\omega_{0,i}=\omega_i^e/2$.
\end{proof}

\begin{figure}[htbp]
\centering
\includegraphics[width=0.92\textwidth]{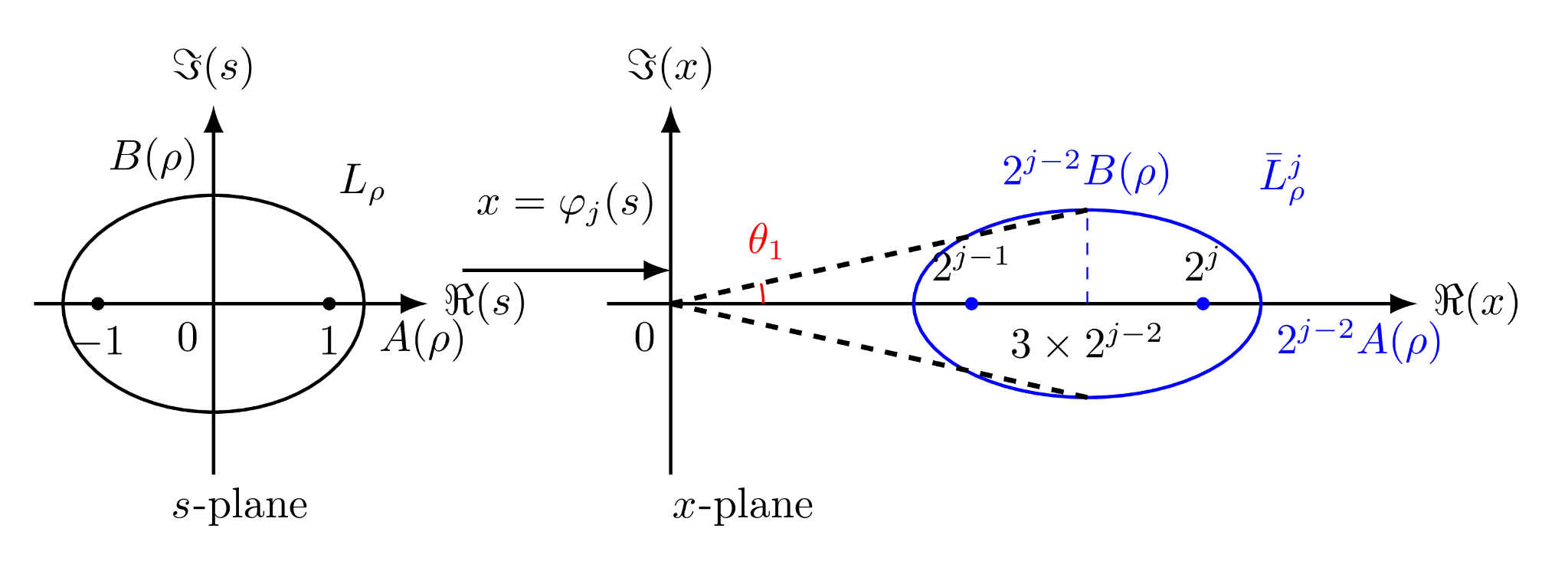}
\caption{The standard Bernstein ellipse $L_\rho$ (left) and its image $\bar L_\rho^j$ over $[2^{j-1},2^j]$ (right). Here $\varphi_j$ denotes the affine map $w_j$ in~\eqref{eq:affine} for $j\geq1$.}
\label{fig:ellipse}
\end{figure}
Figure~\ref{fig:ellipse} shows how the affine map transforms the standard ellipse for each subinterval. By Lemmas~\ref{lem:Gauss_Legendre_error} and~\ref{lem:affine}, the local error bound depends on the quadrature order, the ellipse parameter, and the maximum modulus of $H$ on the image ellipse. Although Lemma~\ref{lem:entire} guarantees analyticity, the rapid decay along the positive real axis need not persist away from it. To retain this decay, we adjust the flatness of the ellipse on each subinterval.

\begin{theorem}[Discretization error]
	\label{thm:ISOE_discretization_error}
Let $r,\upsilon>0$ and let $n,M$ be positive integers. On $I_0=[0,1]$ and each $I_j=[2^{j-1},2^j]$ for $1\le j\le J$, use the Gauss--Legendre rule with $n_j$ nodes. Set
	\[
	\varrho:=\cos\frac{5\pi}{12},\qquad
	B_{\max}:=2\sqrt{2}\sin\frac{5\pi}{12n},\qquad
	\rho_{\max}:=B_{\max}+\sqrt{1+B_{\max}^2}.
	\]
Fix $1<\rho_*\le\rho_{\max}$ and $0<\delta<\pi/2$, and set $A_*:=A(\rho_*)$ and $\gamma:=\cos\delta$. For $j=1,\ldots,J$, choose
	\begin{equation}
		\rho_j=
		\min\left\{
		\rho_*,
		\lambda_j+\sqrt{1+\lambda_j^2}
		\right\},
		\qquad
		\lambda_j:=
		\frac{\delta}
		{n(3+A_*)^{n-1}2^{n(j-2)}}.
		\label{eq:rho_j_selection}
	\end{equation}
Fix any $\rho_0>1$. Then, for all positive integers $n_0,\ldots,n_J$, the ISOE discretization error satisfies
	\begin{equation}
		\sum_{j=0}^{J}E_j
		\leq
		\sum_{j=0}^{J}
		\frac{C_j}{\rho_j^{2n_j}},
		\label{eq:ISOE_discretization_error}
	\end{equation}
where $\bar L_{\rho_j}^j:=w_j(L_{\rho_j})$ and
\[
 M_j^e(\rho_j):=\max_{z\in\bar L_{\rho_j}^j}|H(z)|,\qquad
 C_j:=\begin{cases}
 13M_0^e(\rho_0), & j=0,\\
 13\cdot 2^{j-1}M_j^e(\rho_j), & j\ge1.
 \end{cases}
\]

Moreover, for fixed $r,\upsilon,n,M,\rho_*,\delta$, there exist positive constants $C_1^*,C_2^*,C_3^*$, independent of $j$ and $n_j$, such that for every $j\ge1$,
	\begin{equation}
		M_j^e(\rho_j)
		\leq
		C_1^*2^{j(n-1)}
		\mathrm{e}^{-C_2^*2^{jn}},
		\label{eq:maximum_modulus_decay}
	\end{equation}
and
	\begin{equation}
		C_j\leq
		C_3^*2^{jn}
		\mathrm{e}^{-C_2^*2^{jn}}.
		\label{eq:Cj_decay}
	\end{equation}
\end{theorem}

\begin{proof}
The proof has six steps. For $j\ge1$, we first bound the quadrature error in terms of the maximum modulus. We then bound the argument and modulus of points on the image ellipse and choose its vertical semiaxis. These bounds allow us to estimate $H$ on the ellipse. Finally, we treat $I_0$ separately and sum the local estimates.

	\medskip
	\noindent
\textbf{Step 1. Quadrature error on each subinterval.}\par\nobreak
\noindent For $j\ge1$, the function $\Psi_j=H\circ w_j$ is entire by Lemma~\ref{lem:entire}. Lemmas~\ref{lem:Gauss_Legendre_error} and~\ref{lem:affine} thus give, for every $n_j\ge1$,
	\begin{equation}
			E_j
			\leq
			\frac{13\cdot2^{j-1}M_j^e(\rho_j)}
			{\rho_j^{2n_j}}
			=
			\frac{C_j}{\rho_j^{2n_j}},
		\label{eq:local_quadrature_error}
	\end{equation}
where the maximum of $|\Psi_j|$ on $L_{\rho_j}$ equals that of $|H|$ on $\bar L_{\rho_j}^{j}$. With $A_j=A(\rho_j)$ and $B_j=B(\rho_j)$, we parameterize the image ellipse by
	\begin{equation}
		\bar z_j=
		2^{j-2}
		\left[
		3+A_j\cos\varsigma
		+\mathrm{i}B_j\sin\varsigma
		\right],
		\qquad
		\varsigma\in[0,2\pi],
		\label{eq:mapped_ellipse}
	\end{equation}
where the center is $3\cdot2^{j-2}$, the semiaxis lengths are $2^{j-2}A_j$ and $2^{j-2}B_j$, and the foci are the endpoints of $I_j$. To estimate $M_j^e(\rho_j)$ in~\eqref{eq:local_quadrature_error}, we need bounds on the real and imaginary parts of $\bar z_j^n$.

	\medskip
	\noindent
\textbf{Step 2. A bound on the argument along the image ellipse.}\par\nobreak
\noindent By~\eqref{eq:A-B}, we can write the integrand $H(z)$ as
	\begin{equation}
			H(z)=nz^{n-1}\bigg[
			\frac{r^M}{\Gamma(\upsilon+M)}
			\mathrm{e}^{-(\upsilon+M)z^n-r\mathrm{e}^{-z^n}}
			+
			\frac{1}{\Gamma(\upsilon)}
			\mathrm{e}^{\upsilon z^n-r\mathrm{e}^{z^n}}
			\bigg].
		\label{eq:H_complex_expression}
	\end{equation}

The factor $\mathrm e^{-(\upsilon+M)z^n}$ in~\eqref{eq:H_complex_expression} decays in modulus as $\re(z^n)$ increases. Since $B_j\le B_{\max}<2\sqrt2$, we have $A_j=\sqrt{1+B_j^2}<3$. Hence~\eqref{eq:mapped_ellipse} gives $\re\bar z_j\ge2^{j-2}(3-A_j)>0$. For $\theta_j=\arg\bar z_j$, we seek the sharper estimate
	\begin{equation}
		|\theta_j|\leq\frac{5\pi}{12n},
		\label{eq:argument_constraint}
	\end{equation}
which guarantees that $\cos(n\theta_j)\ge\varrho=(\sqrt6-\sqrt2)/4>0$. By symmetry, it suffices to maximize $\tan\theta_j$ over $0\le\varsigma\le\pi$. We have
\[
 f(\varsigma):=\tan\theta_j=\frac{B_j\sin\varsigma}{3+A_j\cos\varsigma},\qquad
 f'(\varsigma)=\frac{B_j(3\cos\varsigma+A_j)}{(3+A_j\cos\varsigma)^2}.
\]
The derivative changes sign from positive to negative at $\cos\varsigma=-A_j/3$. Evaluating $f$ at this point and using $A_j^2-B_j^2=1$ gives
	\begin{equation}
	\max_{\bar z_j\in\bar L_{\rho_j}^j}|\theta_j|
	=\arctan\frac{B_j}{\sqrt{9-A_j^2}}
	=\arcsin\frac{B_j}{2\sqrt{2}}.
	\label{eq:maximum_argument}
	\end{equation}
By~\eqref{eq:argument_constraint} and~\eqref{eq:maximum_argument}, the argument constraint is equivalent to $B_j\le 2\sqrt2\sin(5\pi/(12n))=B_{\max}$. Since $\rho_j=B_j+\sqrt{1+B_j^2}$, we can express this condition as
	\begin{equation}
	 1<\rho_j\le\rho_{\max}.
	 \label{eq:rho_max_constraint}
	\end{equation}

	\medskip
	\noindent
\textbf{Step 3. Bounds on the modulus along the image ellipse.}\par\nobreak
\noindent From~\eqref{eq:mapped_ellipse}, we have $|\bar z_j|\ge\re\bar z_j\ge2^{j-2}(3-A_j)$. For the upper bound, we use $B_j\le A_j$ to obtain $|A_j\cos\varsigma+\mathrm{i}B_j\sin\varsigma|\le A_j$. The triangle inequality then gives
	\begin{equation}
	 d_j\le|\bar z_j|\le D_j,\qquad
	 d_j:=2^{j-2}(3-A_j),\quad D_j:=2^{j-2}(3+A_j).
	 \label{eq:ellipse_modulus_bound}
	\end{equation}
The lower and upper bounds are attained at the leftmost and rightmost points of the ellipse, respectively. Since $A_j\le A_*<3$, the constants $d_*=(3-A_*)/4$ and $D_*=(3+A_*)/4$ are positive and yield the uniform bounds
	\begin{equation}
		d_*2^j\leq d_j
		\leq|\bar z_j|
		\leq D_j\leq D_*2^j.
		\label{eq:uniform_modulus_bound}
	\end{equation}

Combining the lower bound with the argument estimate from Step~2 gives $\re(\bar z_j^n)=|\bar z_j|^n\cos(n\theta_j)\ge\varrho d_j^n\ge\varrho d_*^n2^{jn}$.

	\medskip
	\noindent
\textbf{Step 4. Choosing the flatness of the ellipse for each subinterval.}\par\nobreak
\noindent To see why a lower bound on $\re(\bar z_j^n)$ alone cannot control the nested exponentials in~\eqref{eq:H_complex_expression}, observe that
	\begin{equation*}
		\left|
		\mathrm{e}^{-r\mathrm{e}^{\pm\bar z_j^n}}
		\right|
		=
		\exp\left\{
		-r\mathrm{e}^{\pm\operatorname{Re}(\bar z_j^n)}
		\cos\bigl(\operatorname{Im}(\bar z_j^n)\bigr)
		\right\}.
	\end{equation*}
If the cosine is negative, the modulus can grow rapidly. We therefore limit the length of the vertical semiaxis so that $|\Ima(\bar z_j^n)|\le\delta$. For any $z\in\mathbb C$, we have
\[
 |\Ima(z^n)|=\tfrac12|z-\overline z|\,
 \left|\sum_{k=0}^{n-1}z^{n-1-k}\overline z^{\,k}\right|
 \le n|z|^{n-1}|\Ima z|.
\]
Combining $|\Ima\bar z_j|\le2^{j-2}B_j$ from~\eqref{eq:mapped_ellipse} with the upper bound in~\eqref{eq:ellipse_modulus_bound}, we obtain
	\begin{equation*}
			|\operatorname{Im}(\bar z_j^n)|
			\leq
			nD_j^{n-1}2^{j-2}B_j
			\leq
			n(3+A_*)^{n-1}2^{n(j-2)}B_j.
	\end{equation*}

It therefore suffices to require
\[
 B_j\le\lambda_j=\frac{\delta}{n(3+A_*)^{n-1}2^{n(j-2)}},
 \qquad\text{or equivalently}\qquad
 \rho_j\le\lambda_j+\sqrt{1+\lambda_j^2}.
\]
Imposing the additional restriction $\rho_j\le\rho_*\le\rho_{\max}$ to satisfy~\eqref{eq:rho_max_constraint} leads to~\eqref{eq:rho_j_selection}.

Although the quadrature ends at $J$, we can extend this choice to all $j\ge1$ to study intervals far from the origin. Since $\lambda_j$ is proportional to $2^{-jn}$, we eventually have $B_j=\lambda_j$ and $\rho_j-1=\lambda_j+O(\lambda_j^2)$. Thus
	\begin{equation}
		\rho_j-1\asymp2^{-jn}.
		\label{eq:rho_j_asymptotic}
	\end{equation}

The standard ellipse becomes flatter as $j$ increases. For sufficiently large $j$, the vertical semiaxis of the image ellipse has length
	\[
	 2^{j-2}B_j=\frac{\delta}{n(3+A_*)^{n-1}}\,2^{-(n-1)(j-2)}.
	\]
For $n=1$, this length remains equal to $\delta$. For $n\ge2$, it tends to zero as $j$ increases. In either case, the ratio of the minor to the major semiaxis tends to zero.

Thus the choice in~\eqref{eq:rho_j_selection} ensures that every point $\bar z_j\in\bar L_{\rho_j}^{j}$ satisfies
	\begin{equation}
			\operatorname{Re}(\bar z_j^n)
			\geq\varrho d_j^n,~~~
			|\operatorname{Im}(\bar z_j^n)|
			\leq\delta,~~~
			\cos\bigl(\operatorname{Im}(\bar z_j^n)\bigr)
			\geq\gamma>0.
		\label{eq:ellipse_constraints}
	\end{equation}

	\medskip
	\noindent
\textbf{Step 5. Maximum modulus of the integrand on the ellipse.}\par\nobreak
\noindent Write $\bar z_j^n=a+\mathrm{i}b$. Applying the triangle inequality and the modulus formula for complex exponentials to~\eqref{eq:H_complex_expression}, we obtain
	\begin{equation}
			|H(\bar z_j)|
			\leq n|\bar z_j|^{n-1}\bigg[
			\frac{r^M}{\Gamma(\upsilon+M)}
			\mathrm{e}^{-(\upsilon+M)a-r\mathrm{e}^{-a}\cos b}
			+
			\frac{1}{\Gamma(\upsilon)}
			\mathrm{e}^{\upsilon a-r\mathrm{e}^{a}\cos b}
			\bigg].
		\label{eq:H_modulus}
	\end{equation}

By~\eqref{eq:ellipse_constraints}, we have $a\ge\varrho d_j^n$ and $\cos b\ge\gamma>0$. The first exponential in~\eqref{eq:H_modulus} therefore satisfies
	\begin{equation}
			\mathrm{e}^{-(\upsilon+M)a-r\mathrm{e}^{-a}\cos b}
			\leq\mathrm{e}^{-(\upsilon+M)a}
			\leq
			\mathrm{e}^{-(\upsilon+M)\varrho d_j^n}.
		\label{eq:first_exponential_bound}
	\end{equation}

To extract the same decay from the second exponential, we write
	\begin{equation}
			\mathrm{e}^{\upsilon a-r\mathrm{e}^{a}\cos b}
			\leq
			\mathrm{e}^{\upsilon a-r\gamma\mathrm{e}^{a}}
			=
			\mathrm{e}^{-(\upsilon+M)a}
			\mathrm{e}^{(2\upsilon+M)a-r\gamma\mathrm{e}^{a}}.
		\label{eq:second_exponential_decomposition}
	\end{equation}

Set $y=\mathrm e^a$ and $p=2\upsilon+M$. The last factor in~\eqref{eq:second_exponential_decomposition} then becomes $y^p\mathrm e^{-r\gamma y}$. It attains its maximum over $y>0$ at $y=p/(r\gamma)$, so
	\begin{equation}
			\mathrm{e}^{\upsilon a-r\mathrm{e}^{a}\cos b}
			\leq
			\left(
			\frac{2\upsilon+M}{\mathrm{e}r\gamma}
			\right)^{2\upsilon+M}
			\mathrm{e}^{-(\upsilon+M)\varrho d_j^n}.
		\label{eq:second_exponential_bound}
	\end{equation}

Substituting~\eqref{eq:first_exponential_bound} and~\eqref{eq:second_exponential_bound} into~\eqref{eq:H_modulus} and using $|\bar z_j|\leq D_j$, we obtain
	\begin{equation*}
		M_j^e(\rho_j)
		\leq
		\mathcal{C}D_j^{n-1}
		\mathrm{e}^{-(\upsilon+M)\varrho d_j^n},
	\end{equation*}
where
	\begin{equation*}
		\mathcal{C}:=
		n\left[
		\frac{r^M}{\Gamma(\upsilon+M)}
		+
		\frac{1}{\Gamma(\upsilon)}
		\left(
		\frac{2\upsilon+M}{\mathrm{e}r\gamma}
		\right)^{2\upsilon+M}
		\right].
	\end{equation*}

Applying the uniform bounds in~\eqref{eq:uniform_modulus_bound}, we find
\[
 M_j^e(\rho_j)\le\mathcal C(D_*2^j)^{n-1}
 \mathrm e^{-(\upsilon+M)\varrho(d_*2^j)^n}
 = C_1^*2^{j(n-1)}\mathrm e^{-C_2^*2^{jn}}.
\]
This proves~\eqref{eq:maximum_modulus_decay} with $C_1^*=\mathcal C D_*^{n-1}$ and $C_2^*=(\upsilon+M)\varrho d_*^n$. Neither constant depends on $j$ or $n_j$.

	\medskip
	\noindent
\textbf{Step 6. Overall discretization error.}\par\nobreak
\noindent For $j=1,\ldots,J$, the maximum modulus estimate~\eqref{eq:maximum_modulus_decay} gives
	\begin{equation}
			C_j
			=13\cdot2^{j-1}M_j^e(\rho_j)
			\leq
			13\cdot2^{j-1}C_1^*
			2^{j(n-1)}\mathrm{e}^{-C_2^*2^{jn}}
			=
			C_3^*2^{jn}\mathrm{e}^{-C_2^*2^{jn}},
		\label{eq:Cj_explicit_estimate}
	\end{equation}
where $C_3^*=13C_1^*/2$. This proves~\eqref{eq:Cj_decay}. Substituting~\eqref{eq:Cj_explicit_estimate} into~\eqref{eq:local_quadrature_error} gives
	\begin{equation}
		E_j
		\leq
		\frac{
			C_3^*2^{jn}\mathrm{e}^{-C_2^*2^{jn}}
		}{\rho_j^{2n_j}},
		\qquad j=1,\ldots,J.
		\label{eq:local_explicit_error}
	\end{equation}

The image ellipse for $I_0$ need not lie in the right half-plane, so we estimate the modulus directly. For any fixed $\rho_0>1$, the map $w_0(s)=(s+1)/2$ gives
\[
 \bar z_0=\tfrac12[1+A(\rho_0)\cos\varsigma+\mathrm iB(\rho_0)\sin\varsigma],
 \qquad |\bar z_0|\le D_0:=\tfrac12[1+A(\rho_0)].
\]
The inequality follows from $B(\rho_0)<A(\rho_0)$. Since $|\re(\bar z_0^n)|\le D_0^n$ and $|\mathrm e^{\pm\bar z_0^n}|\le\mathrm e^{D_0^n}$, each nested exponential has modulus at most $\exp(r\mathrm e^{D_0^n})$. Thus~\eqref{eq:H_complex_expression} yields
\[
	M_0^e(\rho_0)
	:=
	\max_{\bar z_0\in\bar L_{\rho_0}^{0}}
	|H(\bar z_0)|
	\leq
	nD_0^{n-1}
	\left[
	\frac{r^M\mathrm{e}^{(\upsilon+M)D_0^n}}
	{\Gamma(\upsilon+M)}
	+
	\frac{\mathrm{e}^{\upsilon D_0^n}}
	{\Gamma(\upsilon)}
	\right]
	\mathrm{e}^{r\mathrm{e}^{D_0^n}}
	<+\infty.
\]

Applying Lemma~\ref{lem:Gauss_Legendre_error} with the scaling factor $1/2$ from the affine map gives
\begin{equation}
	E_0
	\leq
	\frac{13M_0^e(\rho_0)}{\rho_0^{2n_0}}
	=
	\frac{C_0}{\rho_0^{2n_0}}.
	\label{eq:first_interval_error}
\end{equation}

Summing the local estimates~\eqref{eq:local_quadrature_error} and~\eqref{eq:first_interval_error} over all subintervals proves~\eqref{eq:ISOE_discretization_error}.
\end{proof}

\begin{remark}
\label{rem:far-intervals}
For the ellipses chosen in Theorem~\ref{thm:ISOE_discretization_error}, it follows from~\eqref{eq:rho_j_asymptotic} that $\rho_j-1\asymp2^{-jn}$. Although $\rho_j$ approaches $1$, the factor $2^{jn}\mathrm{e}^{-C_2^*2^{jn}}$ in~\eqref{eq:local_explicit_error} still tends to zero. Thus, for any prescribed local tolerance, a single node suffices on each sufficiently distant subinterval. This conclusion does not require the node counts to decrease monotonically from one subinterval to the next.
For very small $r$, however, the factor involving $r^{-(2\upsilon+M)}$ in~\eqref{eq:second_exponential_bound} can make the bound large.
\end{remark}

\subsection{Node selection and parameter choices}
\label{sec:node-selection}

Once we fix $J$ using the tail estimate in Section~\ref{sec:truncation}, the bounds in Section~\ref{sec:quadrature} tell us how many nodes suffice on each subinterval, given the ellipse parameter and the maximum modulus of $H$.

\begin{theorem}[Selection of the number of Gauss--Legendre nodes]
	\label{thm:Gauss_Legendre_nodes}
Under the assumptions of Theorem~\ref{thm:ISOE_discretization_error}, prescribe a tolerance $\varepsilon>0$ for the tail error and for the quadrature error on each subinterval. Choose $J$ according to Theorem~\ref{thm:truncation} so that $R_J\le\varepsilon$, using~\eqref{eq:truncation_J} when $\varepsilon<C_R$. To ensure that $E_j\le\varepsilon$ on each $I_j$, it suffices to take
	\begin{equation}
		n_j=
		\max\left\{
		1,\,
		\left\lceil
		\frac{\ln C_j-\ln\varepsilon}
		{2\ln\rho_j}
		\right\rceil
		\right\},
		\qquad j=0,1,\ldots,J,
		\label{eq:Gauss_Legendre_nodes}
	\end{equation}
where $C_j$ and $\rho_j$ are as in Theorem~\ref{thm:ISOE_discretization_error} and $\lceil\cdot\rceil$ denotes the ceiling function. The resulting ISOE approximation to $r^{-\upsilon}$ has a total error of at most $(J+2)\varepsilon$.
\end{theorem}

 \begin{proof}
By~\eqref{eq:local_quadrature_error} and~\eqref{eq:first_interval_error}, we need only ensure that $\rho_j^{2n_j}\ge C_j/\varepsilon$. Taking logarithms and choosing the smallest admissible positive integer yields~\eqref{eq:Gauss_Legendre_nodes}. Combining the local bounds with $R_J\le\varepsilon$, we obtain
	\[
	\left|r^{-\upsilon}-\mathrm{ISOE}(r)\right|
	\leq R_J+\sum_{j=0}^{J}E_j
	\leq\varepsilon+(J+1)\varepsilon
	=(J+2)\varepsilon.
	\]
Here \(\mathrm{ISOE}(r)\) denotes the finite-sum approximation in~\eqref{eq:isoe-approx}.
\end{proof}
The tolerance $\varepsilon$ bounds each error term separately. For $0<\upsilon<1$, the normalization in Section~\ref{sec:laplace-kernels} therefore yields, at the prescribed $r>0$,
\[
 |\rho_\upsilon(r)|\le\frac{(J+2)\varepsilon}{\Gamma(1-\upsilon)}.
\]
If the tolerance applies to the total error in the power-function approximation, we can allocate half to the tail when choosing $J$ and divide the remaining half equally among the $J+1$ subintervals.

\begin{remark}[Selection of ISOE parameters]
\label{rem:node-selection}
Given $r,\upsilon,n,M$ and a local tolerance $\varepsilon$, we choose the ISOE parameters as follows.
\begin{enumerate}[label=(\arabic*),itemsep=2pt,parsep=0pt]
\item \textbf{Truncation.} Choose $J$ according to Theorem~\ref{thm:truncation} so that $R_J\le\varepsilon$. Partition $[0,2^J]$ into $I_0,\ldots,I_J$.
\item \textbf{Ellipses.} Fix $1<\rho_*\le\rho_{\max}$ and $0<\delta<\pi/2$. Choose the ellipse parameter according to~\eqref{eq:rho_j_selection} for $j\ge1$ and use any fixed $\rho_0>1$ on $I_0$.
\item \textbf{Maximum moduli.} Estimate $M_j^e(\rho_j)$ on each image ellipse as in the proof of Theorem~\ref{thm:ISOE_discretization_error}. This gives $C_j$ or an upper bound for it.
\item \textbf{Node counts.} Substitute these bounds into~\eqref{eq:Gauss_Legendre_nodes} of Theorem~\ref{thm:Gauss_Legendre_nodes}. The resulting node counts ensure that $E_j\le\varepsilon$ and that the total error is at most $(J+2)\varepsilon$.
\end{enumerate}
Remark~\ref{rem:far-intervals} explains why fewer nodes may suffice on more distant subintervals. These node counts suffice to meet the prescribed tolerance. In the experiments, we use the configuration selected in Section~\ref{sec:parameters}.
\end{remark}

\subsection{ISOE parameter choices and numerical validation}
\label{sec:parameters}

The rule in Remark~\ref{rem:node-selection} of Section~\ref{sec:node-selection} guarantees the prescribed accuracy for the power-function approximation. In practice, estimating the maximum modulus on each subinterval for every new problem incurs additional cost. Conservative estimates may also lead to unnecessarily large node counts. To assess how the parameters affect accuracy and choose a configuration for subsequent experiments, we consider the scalar problem
\[
    \Ccap u(t)=f(t),\quad t>0,
\]
where the source term and the corresponding exact solution are given, respectively, by
\begin{equation*}
	f(t) = \frac{\Gamma(0.1)}{\Gamma(0.1-\beta)} t^{-0.9-\beta},
	\qquad
	u(t) = 1+t^{-0.9}.
\end{equation*}
The exact solution is strongly singular near $t=0$. In Section~\ref{sec:parameter-accuracy}, we use this example to study how the parameters affect the error. In Section~\ref{sec:node-distribution}, we examine the distribution of nodes across the subintervals and choose the parameters for subsequent experiments.

\subsubsection{Effects of \texorpdfstring{$\varepsilon$}{epsilon} and \texorpdfstring{$M$}{M} on accuracy}
\label{sec:parameter-accuracy}

\begin{figure}[htbp]
	\centering
	\begin{subfigure}[b]{0.46\textwidth}
		\centering
		\includegraphics[width=\linewidth]{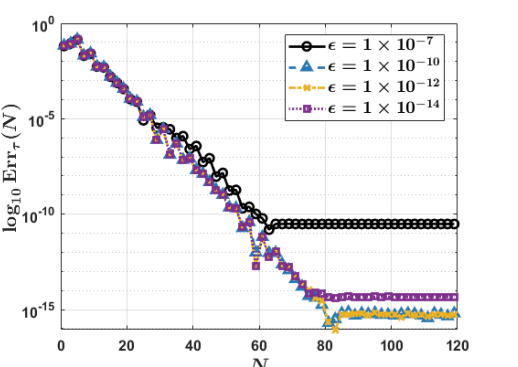}
\caption{Different tolerances $\varepsilon$}
	\label{fig:eps-effect}
	\end{subfigure}
	\hfill
	\begin{subfigure}[b]{0.46\textwidth}
		\centering
		\includegraphics[width=\linewidth]{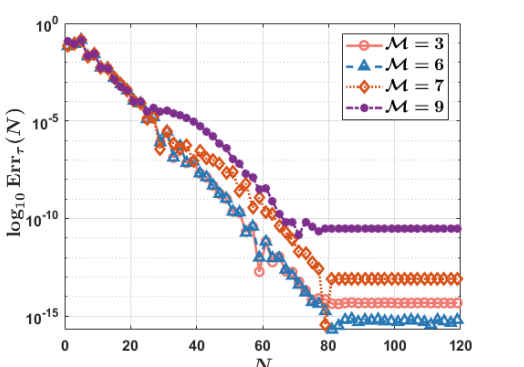}
\caption{Different numbers $M$ of integrations by parts}
	\label{fig:M-effect}
	\end{subfigure}
\caption{Numerical error of ISOE versus the number $N$ of contour nodes for different parameter choices.}
\label{fig:ISOE_parameter_error}
\end{figure}

We first study how the ISOE error depends on the tolerance $\varepsilon$ and the number $M$ of integrations by parts. We fix
\[
 t=1,\quad \beta=0.75,\quad n=2,\quad \rho=1.5,\quad J=4,
\]
and choose $\Lambda=10$, $t_0=0.1$, and $\theta=0.6767$ for the contour. Figure~\ref{fig:ISOE_parameter_error} shows how the error varies with the number $N$ of contour nodes.

For $M=6$, all four error curves in Fig.~\ref{fig:ISOE_parameter_error}\subref{fig:eps-effect} fall rapidly before leveling off. For $\varepsilon=10^{-7}$, the error stabilizes near $10^{-11}$. The curves for $\varepsilon=10^{-10}$ and $10^{-12}$ nearly coincide and both reach errors of order $10^{-15}$. Reducing $\varepsilon$ further to $10^{-14}$ yields no gain in accuracy and may increase the cost of quadrature. We therefore use $\varepsilon=10^{-10}$.

At this tolerance, Fig.~\ref{fig:ISOE_parameter_error}\subref{fig:M-effect} compares the errors for $M=3,6,7,9$. The smallest error, of order $10^{-15}$, occurs at $M=6$, which we use in subsequent tests. Increasing $M$ to $7$ or $9$ leads to larger errors. Thus, although repeated integration by parts accelerates the decay of the integrand on the real axis and helps reduce the truncation error, overall accuracy need not improve monotonically.

\subsubsection{Distribution of quadrature nodes and choice of parameters}
\label{sec:node-distribution}

We next examine how $M$, $\beta$, and $t$ affect the total number of Gauss--Legendre nodes
\[
 N_{\mathrm{ISOE}}:=\sum_{j=0}^J n_j.
\]
We fix $n=2$, $\rho=1.5$, $J=4$, and $\varepsilon=10^{-10}$ and use at least $10$ nodes on each subinterval.

\begin{figure}[htbp]
	\centering
	\begin{subfigure}[b]{0.30\textwidth}
		\centering
			\includegraphics[width=\linewidth]{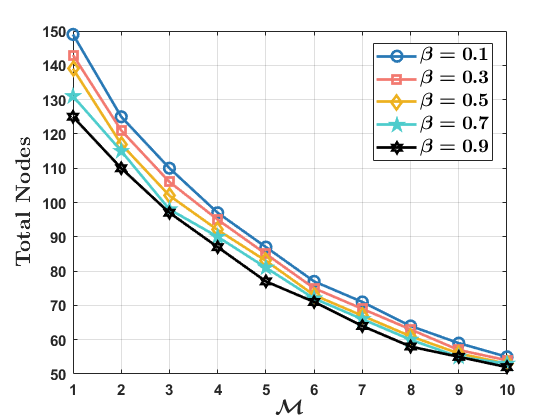}
\caption{Integrations by parts $M$}\label{fig:nodes-M}
	\end{subfigure}
		\hfill
	\begin{subfigure}[b]{0.30\textwidth}
		\centering
		\includegraphics[width=\linewidth]{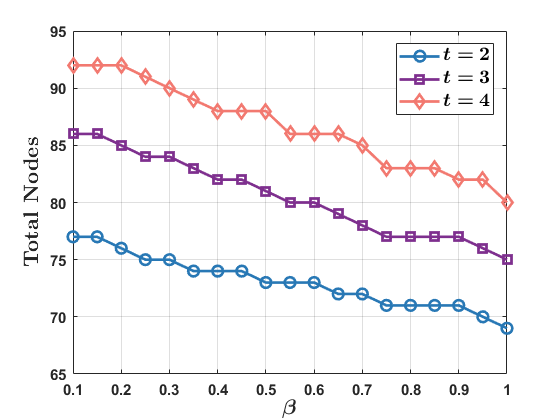}
\caption{Fractional order $\beta$}\label{fig:nodes-beta}
	\end{subfigure}
	\hfill
	\begin{subfigure}[b]{0.30\textwidth}
		\centering
		\includegraphics[width=\linewidth]{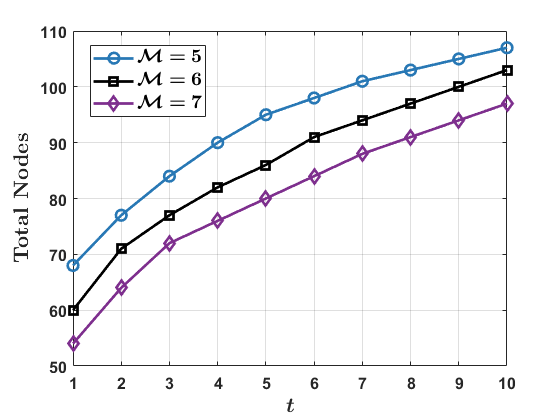}
\caption{Evaluation time $t$}\label{fig:nodes-time}
	\end{subfigure}
\caption{Effects of the parameters on the total number of quadrature nodes in ISOE.}
\label{fig:ISOE_total_nodes}
\end{figure}

At $t=2$, increasing $M$ substantially reduces the total node count for every $\beta$ tested (Fig.~\ref{fig:ISOE_total_nodes}\subref{fig:nodes-M}). This reduction is consistent with the faster decay of the integrand on distant subintervals. Figures~\ref{fig:ISOE_total_nodes}\subref{fig:nodes-beta} and~\ref{fig:ISOE_total_nodes}\subref{fig:nodes-time} show that the total count generally decreases with $\beta$ and increases with $t$. Both effects are weaker than that of $M$.

To see how the nodes are distributed among the subintervals, we fix $M=6$ and take
\[
t=2,\,3,\,4,\qquad
\beta=0.9,\,0.5,\,0.1.
\]
Table~\ref{tab:ISOE_nodes} lists the resulting node counts for each subinterval.

    \begin{table}[!ht]
	\centering
\caption{Number of Gauss--Legendre nodes on each subinterval at different times $t$ and fractional orders $\beta$.}
\label{tab:ISOE_nodes}
		\small\setlength{\tabcolsep}{4pt}
		\begin{tabular}{c|ccc|ccc|ccc}
			\Xhline{1.5pt}
			~ & \multicolumn{3}{c|}{$t=2$} & \multicolumn{3}{c|}{$t=3$} &\multicolumn{3}{c}{$t=4$}\\
			\Xcline{2-10}{0.5pt}
Nodes & $\beta=0.9$ & $\beta=0.5$ & $\beta=0.1$ & $\beta=0.9$ & $\beta=0.5$ & $\beta=0.1$ & $\beta=0.9$ & $\beta=0.5$ & $\beta=0.1$\\
			\Xcline{1-10}{1pt}
			$n_0$ & 23 & 24 & 25 & 26 & 27 & 28 & 28 & 29 & 30\\
			$n_1$ & 18 & 19 & 19 & 21 & 22 & 23 & 23 & 25 & 26\\
			$n_2$ & 10 & 10 & 12 & 10 & 12 & 13 & 11 & 14 & 15\\
			$n_3$ & 10 & 10 & 11 & 10 & 10 & 12 & 10 & 10 & 11\\
			$n_4$  & 10 & 10 & 10 & 10 & 10 & 10 & 10 & 10 & 10\\
			\Xcline{1-10}{0.5pt}
			$\sum_{j=0}^{4} n_j$ & 71 & 73 & 77 & 77 & 81 & 86 & 82 & 88 & 92\\
			\Xhline{1.5pt}
	\end{tabular}
\end{table}

We then fix $t=2$ and take
\[
M=2,\,5,\,8,\qquad
\beta=0.8,\,0.6,\,0.4.
\]
Table~\ref{tab:ISOE_nodes_M} gives the number of nodes on each subinterval for each pair of parameter values.

 \begin{table}[!ht]
	\centering
		\caption{
Number of quadrature nodes on each subinterval for different values of $\beta$ and $M$ ($t=2$, $n=2$, $\rho=1.5$, $J=4$, $\varepsilon=10^{-10}$).}
	\label{tab:ISOE_nodes_M}
		\small\setlength{\tabcolsep}{4pt}
		\begin{tabular}{c|ccc|ccc|ccc}
			\Xhline{1.5pt}
			~ & \multicolumn{3}{c|}{$M=2$} & \multicolumn{3}{c|}{$M=5$} &\multicolumn{3}{c}{$M=8$}\\
			\Xcline{2-10}{0.5pt}
Nodes & $\beta=0.8$ & $\beta=0.6$ & $\beta=0.4$ & $\beta=0.8$ & $\beta=0.6$ & $\beta=0.4$ & $\beta=0.8$ & $\beta=0.6$ & $\beta=0.4$\\
			\Xcline{1-10}{0.5pt}
			$n_0$ & 30 & 31 & 31 & 25 & 26 & 26 & 18 & 19 & 19\\
			$n_1$ & 29 & 30 & 31 & 21 & 22 & 23 & 11 & 12 & 13\\
			$n_2$ & 26 & 27 & 28 & 12 & 13 & 14 & 10 & 10 & 10\\
			$n_3$ & 17 & 18 & 20 & 10 & 10 & 10 & 10 & 10 & 10\\
			$n_4$ & 10 & 10 & 10 & 10 & 10 & 10 & 10 & 10 & 10\\
			\Xcline{1-10}{0.5pt}
			$\sum_{j=0}^{4} n_j$ & 112 & 116 & 120 & 78 & 81 & 83 & 59 & 61 & 62\\
			\Xhline{1.5pt}
	\end{tabular}
\end{table}

Tables~\ref{tab:ISOE_nodes} and~\ref{tab:ISOE_nodes_M} confirm the trends in Fig.~\ref{fig:ISOE_total_nodes}. At $t=2$ and $\beta=0.4$, raising $M$ from $2$ to $5$ and then to $8$ reduces the total node count from $120$ to $83$ and then to $62$.

For every parameter combination tested, $n_j$ is nonincreasing in $j$. The decrease on distant subintervals is more pronounced for larger $M$. At $t=2$ and $\beta=0.4$, for example, the node counts for $M=2$ and $M=8$ are, respectively,
\[
(31,31,28,20,10)
\quad\text{and}\quad
(19,13,10,10,10).
\]
These results illustrate how faster decay through integration by parts and a nonuniform distribution of nodes reduce the cost of quadrature. Since large values of $M$ can impair accuracy (Fig.~\ref{fig:ISOE_parameter_error}\subref{fig:M-effect}), we retain $M=6$. Since the node counts depend less strongly on $t$ and $\beta$, we select the nodes once to avoid repeating this computation. Unless otherwise stated, we use the configuration in Table~\ref{tab:ISOE_nodes} corresponding to $t=3$ and $\beta=0.1$ for all subsequent experiments. Specifically, we take
\[
M=6,\quad n=2,\quad \rho=1.5,\quad
J=4,\quad \varepsilon=10^{-10},
\quad
\{n_j\}_{j=0}^{4}=\{28,23,13,12,10\}.
\]

\subsection{Frequency-domain behavior and local integral estimates for CIM and ISOE near the origin}
\label{sec:CIM_ISOE_comparison}

As in Section~\ref{sec:pre}, the estimate~\eqref{eq:M} for a scalar integrand satisfying the required analyticity and decay conditions in a symmetric strip of half-width $c>0$ takes the form
\begin{equation}
 \mathrm{DE}\le\frac{M_{\rm sym}(c,t)}{\mathrm{e}^{2\pi c/\tau}-1},\qquad
 M_{\rm sym}(c,t)=M(c,t)+M(-c,t),\quad
 M(c,t)=\int_{\mathbb R}|g(\nu+\mathrm{i}c,t)|\,\mathrm{d}\nu,
	\label{eq:ISOE_DE_bound}
\end{equation}
where $g$ and $z$ are defined in~\eqref{eq:g} and~\eqref{eq:contour}, respectively. Both the numerator and the denominator in~\eqref{eq:ISOE_DE_bound} depend on $c$. To isolate the effect of the initial data, we focus on the contribution to $M(c,t)$ from a neighborhood of $\nu=0$. Here the contour approaches the origin as $c\uparrow c_*=\pi/2-\theta$. Studying this local limit does not require analyticity throughout a symmetric strip of half-width $c_*$.

To simplify the analysis, we restrict attention to a single spatial eigenmode of~\eqref{eq:model}. The corresponding scalar initial value problem is
\begin{equation}
	\begin{cases}
		{}_0^CD_t^\beta u(t)
		+\lambda u(t)
		+\lambda\displaystyle\int_0^t
		\kappa_\alpha(t-s)u(s)\,\mathrm{d}s
		=f(t), & t>0,\\[2mm]
		u(0)=u_0,
	\end{cases}
	\label{eq:scalar_ISOE_comparison}
\end{equation}
where $\lambda>0$, $0<\alpha,\beta<1$, and $\kappa_\alpha(t)=t^{\alpha-1}/\Gamma(\alpha)$. For brevity, we write $Q_\beta(z):=Q_\beta^{n,M}(J,z)$ and $Q_{1-\alpha}(z):=Q_{1-\alpha}^{n,M}(J,z)$.
For CIM and ISOE, respectively, Eqs.~\eqref{eq:cim-freq} and~\eqref{eq:isoe-freq} give the following frequency-domain representations of~\eqref{eq:scalar_ISOE_comparison},
\begin{align}
	\widehat{u}_{\mathrm{CIM}}(z)
	&=
	\frac{z^{\beta-1}u_0+\widehat{f}(z)}
	{z^\beta+\lambda+\lambda z^{-\alpha}},
	\label{eq:scalar_CIM_frequency}\\
	\widehat{u}_{\mathrm{ISOE}}(z)
	&=
	\frac{Q_\beta(z)u_0+\widehat{f}(z)}
	{zQ_\beta(z)+\lambda(1+Q_{1-\alpha}(z))}.
	\label{eq:scalar_ISOE_frequency}
\end{align}
Both denominators must be nonzero at every quadrature node used in the computation.
Let $g_{\mathrm{CIM}}$ and $g_{\mathrm{ISOE}}$ denote the corresponding contour integrands. Fix $\mu>0$, $\theta$, $\lambda>0$, and $t>0$. For sufficiently small $\eta>0$, we define the local contribution to the upper boundary integral by
\begin{equation}
	M_k^{(0)}(c,t;\eta)
	:=
	\int_{-\eta}^{\eta}
	|g_k(\nu+\mathrm{i}c,t)|\,\mathrm{d}\nu,
	\qquad
	k\in\{\mathrm{CIM},\mathrm{ISOE}\}.
	\label{eq:local_error_constant}
\end{equation}

\begin{theorem}[Comparison of upper boundary integrals near the origin]
	\label{thm:ISOE_local_comparison}
Suppose that $u_0\neq0$ and that $\widehat{f}(z)$ is analytic near the origin. Fix a finite set of ISOE parameters and write $s:=\alpha+\beta$. Then, as $z\to0$,
	\begin{align}
		\widehat{u}_{\mathrm{CIM}}(z)
		&=
		\frac{u_0}{\lambda}z^{s-1}(1+o(1)),
		\label{eq:CIM_origin_asymptotic}\\
		\widehat{u}_{\mathrm{ISOE}}(z)
		&=
		K_\varepsilon+O(z),
		\qquad
		K_\varepsilon:=
		\frac{Q_\beta(0)u_0+\widehat{f}(0)}
		{\lambda(1+Q_{1-\alpha}(0))}.
		\label{eq:ISOE_origin_asymptotic}
	\end{align}
If, in addition, $0<s<1$, then for sufficiently small $\eta>0$ and $\delta:=c_*-c>0$,
	\begin{equation}
		\frac{M_{\mathrm{ISOE}}^{(0)}(c,t;\eta)}
		{M_{\mathrm{CIM}}^{(0)}(c,t;\eta)}
		\leq
		C_\varepsilon(\eta^2+\delta^2)^{1-s},
		\label{eq:ISOE_local_ratio}
	\end{equation}
where $C_\varepsilon$ is independent of $\eta$ and $\delta$. In particular,
	\begin{equation}
		\lim_{\substack{\eta\to0^+\\c\uparrow c_*}}
		\frac{M_{\mathrm{ISOE}}^{(0)}(c,t;\eta)}
		{M_{\mathrm{CIM}}^{(0)}(c,t;\eta)}
		=0.
		\label{eq:ISOE_local_ratio_limit}
	\end{equation}
\end{theorem}

\begin{proof}
To isolate the leading term in~\eqref{eq:scalar_CIM_frequency}, we multiply the numerator and denominator by $z^\alpha$ and obtain
	\[
	\widehat{u}_{\mathrm{CIM}}(z)
	=
	\frac{u_0}{\lambda}z^{s-1}
	\frac{1+u_0^{-1}z^{1-\beta}\widehat{f}(z)}
	{1+z^\alpha+\lambda^{-1}z^s}.
	\]
Since $\widehat{f}(z)$ is bounded near the origin, the last fraction tends to one. This proves~\eqref{eq:CIM_origin_asymptotic}.

By~\eqref{eq:Q}, both rational functions are analytic near zero, and the positivity of the weights and coefficients ensures that both are positive at zero. Thus the denominator in~\eqref{eq:scalar_ISOE_frequency} tends to the nonzero limit $\lambda(1+Q_{1-\alpha}(0))$. A Taylor expansion at zero gives~\eqref{eq:ISOE_origin_asymptotic}.

To compare the moduli of the two integrands near the origin, we first use the hyperbolic parameterization to write
	\[
	z(\nu+\mathrm{i}c)
	=
	\mu\bigl(
	1-\cosh\nu\cos\delta
	+\mathrm{i}\sinh\nu\sin\delta
	\bigr).
	\]
A direct calculation gives
	\begin{equation}
			|z|=\mu(\cosh\nu-\cos\delta),~~~
			|z'|=\mu\sqrt{\sinh^2\nu+\sin^2\delta}.
		\label{eq:hyperbolic_modulus}
	\end{equation}
Thus, as $(\nu,\delta)\to(0,0)$,
	\begin{equation}
		|z|\sim\frac{\mu}{2}(\nu^2+\delta^2),
		\qquad
		|z'|\sim\mu\sqrt{\nu^2+\delta^2}.
		\label{eq:hyperbolic_asymptotic}
	\end{equation}
Since $|\mathrm{e}^{zt}|\to1$, we can combine these estimates with~\eqref{eq:CIM_origin_asymptotic} and~\eqref{eq:ISOE_origin_asymptotic} to obtain
	\begin{align}
		|g_{\mathrm{CIM}}(\nu+\mathrm{i}c,t)|
		&\sim
		C_{\mathrm C}(\nu^2+\delta^2)^{s-\frac12},
		\label{eq:g_CIM_asymptotic}\\
		|g_{\mathrm{ISOE}}(\nu+\mathrm{i}c,t)|
		&=
		\bigl(C_{\mathrm I}(\varepsilon)+o(1)\bigr)
		(\nu^2+\delta^2)^{\frac12},
		\label{eq:g_ISOE_asymptotic}
	\end{align}
where
	\[
	C_{\mathrm C}
	:=
	\frac{\mu|u_0|}{2\pi\lambda}
	\left(\frac{\mu}{2}\right)^{s-1},
	\qquad
	C_{\mathrm I}(\varepsilon)
	:=\frac{\mu}{2\pi}|K_\varepsilon|.
	\]

Suppose that $0<s<1$. For sufficiently small $\eta$ and $\delta$, the preceding estimates imply that for every $|\nu|\leq\eta$,
	\[
	\frac{|g_{\mathrm{ISOE}}(\nu+\mathrm{i}c,t)|}
	{|g_{\mathrm{CIM}}(\nu+\mathrm{i}c,t)|}
	\leq
	C_\varepsilon(\nu^2+\delta^2)^{1-s}
	\leq
	C_\varepsilon(\eta^2+\delta^2)^{1-s}.
	\]
Multiplying this inequality by $|g_{\mathrm{CIM}}|$ and integrating over $(-\eta,\eta)$ yields~\eqref{eq:ISOE_local_ratio} by the definition in~\eqref{eq:local_error_constant}. Since $1-s>0$, the bound tends to zero in the joint limit, proving~\eqref{eq:ISOE_local_ratio_limit}.
\end{proof}

\begin{remark}
\label{rem:local-error}
Equations~\eqref{eq:g_CIM_asymptotic} and~\eqref{eq:g_ISOE_asymptotic} give a uniform bound for sufficiently small $\eta$ and $\delta$. On $0<|\nu|\le\eta$, both integrands are bounded in modulus, independently of $\delta$, by $C(1+|\nu|^{2s-1})$. Indeed, both are bounded when $s\ge1/2$, while for $0<s<1/2$ we have $(\nu^2+\delta^2)^{s-1/2}\le|\nu|^{2s-1}$. The bound is locally integrable because $2s-1>-1$. Write
	\[
	M_k^{(0)}(c_*^-,t;\eta)
	:=
	\lim_{c\uparrow c_*}M_k^{(0)}(c,t;\eta).
	\]
For each fixed $\nu\ne0$, the point $z(\nu+\mathrm{i}c)$ approaches $\mu(1-\cosh\nu)$ on the negative real axis from above or below according to the sign of $\nu$. The boundary values thus exist almost everywhere on the local interval. By dominated convergence, we may first take the limit $c\uparrow c_*$ under the integral sign. Integrating the asymptotic expressions for the boundary values then yields, as $\eta\to0^+$,
	\begin{equation}
			M_{\mathrm{CIM}}^{(0)}(c_*^-,t;\eta)
			\sim\frac{C_{\mathrm C}}{s}\eta^{2s},~~~
			M_{\mathrm{ISOE}}^{(0)}(c_*^-,t;\eta)
			=C_{\mathrm I}(\varepsilon)\eta^2+o(\eta^2).
		\label{eq:local_error_asymptotic}
	\end{equation}
Thus, for $0<\alpha+\beta<1$, ISOE suppresses the singularity of the transformed solution at the origin. As the neighborhood shrinks, its contribution to the upper boundary integral therefore decays faster for ISOE than for CIM.
\end{remark}

Theorem~\ref{thm:ISOE_local_comparison} establishes analyticity and boundedness at the origin for a fixed finite ISOE approximation. We now quantify how the bound changes when $J$ and $n_j$ vary with the tolerance $\varepsilon$.

\begin{theorem}[Local boundedness of the ISOE frequency-domain solution]
	\label{thm:ISOE_epsilon_bound}
Retain the assumptions of Theorem~\ref{thm:ISOE_local_comparison} on the scalar problem and the source term. Fix positive integers $n,M$ and evaluate the power function at a fixed $r>0$. Use the same truncation parameter $J$, quadrature nodes, and weights for both kernels, allowing $J$ and $n_j$ to depend on $\varepsilon$. Set
	\[
	\upsilon_*:=\min\{\beta,1-\alpha\},
	\qquad
	L_J:=2^{Jn},
	\qquad
	p:=\frac{2^n(1-\alpha-\beta)_+}{M+\upsilon_*},
	\]
where $(x)_+:=\max\{x,0\}$.
For $\upsilon=\beta$ and $\upsilon=1-\alpha$, choose the thresholds $X_\upsilon$ and the constants $C_R^{(\upsilon)}$ in Theorem~\ref{thm:truncation} independently of $\varepsilon$. For sufficiently small $\varepsilon>0$, let $J_\beta$ and $J_{1-\alpha}$ be the respective truncation parameters given by~\eqref{eq:truncation_J}. Take $J=\max\{J_\beta,J_{1-\alpha}\}$, the smallest common value satisfying both requirements.
Then there exist constants $C>0$ and $\kappa\in(0,1)$, independent of $\varepsilon$, $J$, and $n_j$, such that for all sufficiently small $\varepsilon>0$,
	\begin{equation}
		|\widehat{u}_{\mathrm{ISOE}}(z)|
		\leq C\varepsilon^{-p},
		\qquad
		|z|\leq\kappa\mathrm{e}^{-L_J}.
		\label{eq:ISOE_frequency_epsilon}
	\end{equation}
In particular, when $p\leq1$,
	\begin{equation}
		|\widehat{u}_{\mathrm{ISOE}}(z)|
		\leq\frac{C}{\varepsilon},
		\qquad
		|z|\leq\kappa\mathrm{e}^{-L_J}.
		\label{eq:ISOE_frequency_inverse_epsilon}
	\end{equation}
\end{theorem}

\begin{proof}
We first compare the two rational functions at the origin. Set $y_{j,i}:=x_{j,i}^n$ and $a_{j,i}:=nx_{j,i}^{n-1}\omega_{j,i}>0$. By~\eqref{eq:Q}, for any $0<\upsilon<1$,
	\begin{equation}
		Q_\upsilon(0)
		=
		b_\upsilon+
		\sum_{j=0}^{J}\sum_{i=1}^{n_j}
		a_{j,i}
		\left(
		c_\upsilon\mathrm{e}^{-(1-\upsilon)y_{j,i}}
		+
		d_\upsilon\mathrm{e}^{(1-\upsilon)y_{j,i}}
		\right),
		\label{eq:Q_origin_expansion}
	\end{equation}
where the positive constants $b_\upsilon,c_\upsilon,d_\upsilon$ depend only on $\upsilon$ and $M$.

Fix a node and write $y=y_{j,i}\in[0,L_J]$. Estimating the two terms at this node in~\eqref{eq:Q_origin_expansion} together gives
	\[
%	\begin{aligned}
	 c_\beta\mathrm{e}^{-(1-\beta)y}+d_\beta\mathrm{e}^{(1-\beta)y}
	 \le(c_\beta+d_\beta)\mathrm{e}^{(1-\beta)y}
	 \le\frac{c_\beta+d_\beta}{d_{1-\alpha}}\,
	 \mathrm{e}^{(1-\alpha-\beta)_+L_J}\,
	 d_{1-\alpha}\mathrm{e}^{\alpha y}.
%	\end{aligned}
	\]
The factor $d_{1-\alpha}\mathrm e^{\alpha y}$ appears in $Q_{1-\alpha}(0)$ at the same node. Summing with the common positive weights $a_{j,i}$ and absorbing $b_\beta$ into the constant, we obtain
	\begin{equation}
		\frac{Q_\beta(0)}{1+Q_{1-\alpha}(0)}
		\leq
		C\mathrm{e}^{(1-\alpha-\beta)_+L_J}.
		\label{eq:Q_origin_ratio}
	\end{equation}

We next extend the estimate to a neighborhood of the origin. Recall from~\eqref{eq:Q} that each summand has the form $b/(z+a)^m$, where $b>0$, $a\ge\mathrm e^{-L_J}$, and $1\le m\le M+1$. For $|z|\le\kappa\mathrm e^{-L_J}$ with $0<\kappa<1/2$, the ratio $|z/a|$ is at most $\kappa$. It follows that
\[
 \left|\frac b{(z+a)^m}-\frac b{a^m}\right|
 =\frac b{a^m}\left|\left(1+\frac za\right)^{-m}-1\right|
 \le C_M\kappa\frac b{a^m},
\]
where $C_M$ depends only on $M$. Summing over all terms gives
$|Q_\upsilon(z)-Q_\upsilon(0)|\le C_M\kappa Q_\upsilon(0)$.
Choose $\kappa$ small enough that $C_M\kappa\le1/4$. Then
	\[
	|Q_\beta(z)|\leq\frac54Q_\beta(0),
	\qquad
	|1+Q_{1-\alpha}(z)|
	\geq\frac34(1+Q_{1-\alpha}(0)).
	\]
Combining these bounds with~\eqref{eq:Q_origin_ratio}, we also obtain
	\[
	\frac{|zQ_\beta(z)|}{1+Q_{1-\alpha}(0)}
	\leq
	C\kappa\mathrm{e}^{-[1-(1-\alpha-\beta)_+]L_J}
	\leq C\kappa.
	\]
To bound the denominator from below, we reduce $\kappa$ further, if necessary, so that $C\kappa\leq\lambda/4$. Then
	\begin{equation*}
			|zQ_\beta(z)+\lambda(1+Q_{1-\alpha}(z))|
			\geq
			\lambda|1+Q_{1-\alpha}(z)|-|zQ_\beta(z)|
			\geq
			\frac{\lambda}{2}(1+Q_{1-\alpha}(0)).
	\end{equation*}

We now apply this lower bound to~\eqref{eq:scalar_ISOE_frequency}. Using~\eqref{eq:Q_origin_ratio} and the boundedness of $\widehat{f}(z)$ near the origin, we obtain
	\begin{equation}
			|\widehat{u}_{\mathrm{ISOE}}(z)|
			\leq
			C\left(
			1+\frac{Q_\beta(0)}{1+Q_{1-\alpha}(0)}
			\right)\\
			\leq
			C\mathrm{e}^{(1-\alpha-\beta)_+L_J}.
		\label{eq:ISOE_frequency_J}
	\end{equation}

To express this bound in terms of the tolerance, let $\overline C_R=\max\{C_R^{(\beta)},C_R^{(1-\alpha)}\}$. For sufficiently small $\varepsilon$, the logarithmic term in~\eqref{eq:truncation_J} dominates the fixed thresholds for both kernels. Since $J=\max\{J_\beta,J_{1-\alpha}\}$ and $\lceil x\rceil<x+1$, we have
	\begin{equation*}
		L_J=2^{Jn}
		\leq
		\frac{2^n}{M+\upsilon_*}
		\ln\frac{\overline{C}_R}{\varepsilon}.
	\end{equation*}
Substituting this estimate into~\eqref{eq:ISOE_frequency_J} yields
	\[
	|\widehat{u}_{\mathrm{ISOE}}(z)|
	\leq
	C\left(\frac{\overline{C}_R}{\varepsilon}\right)^p
	\leq C\varepsilon^{-p}.
	\]
For $p\leq1$, the fact that $0<\varepsilon<1$ now gives~\eqref{eq:ISOE_frequency_inverse_epsilon}.
\end{proof}

To apply Theorem~\ref{thm:ISOE_epsilon_bound}, we require the local contour segment to lie in the disk specified in~\eqref{eq:ISOE_frequency_epsilon}. If $\eta$ and $\delta$ are sufficiently small and satisfy
\[
\mu(\cosh\eta-\cos\delta)
\leq\kappa\mathrm{e}^{-L_J}
\]
then~\eqref{eq:hyperbolic_modulus} and~\eqref{eq:hyperbolic_asymptotic} give
\begin{equation}
		M_{\mathrm{ISOE}}^{(0)}(c,t;\eta)
		\leq
		C\varepsilon^{-p}
		\int_{-\eta}^{\eta}(|\nu|+\delta)\,\mathrm{d}\nu
		\leq
		C\varepsilon^{-p}(\eta^2+\delta\eta).
	\label{eq:ISOE_local_epsilon_bound}
\end{equation}
In particular, for the parameter values $n=2$ and $M=6$ used here, we have
\[
p=
\frac{4(1-\alpha-\beta)_+}
{6+\min\{\beta,1-\alpha\}}
<\frac23<1.
\]
Fix a sufficiently small $\varepsilon>0$ and choose $\eta>0$ so that $\mu(\cosh\eta-1)<\kappa\mathrm{e}^{-L_J}$. By continuity, the local contour segment remains in the disk for all sufficiently small $\delta>0$. We may therefore take the limit $c\uparrow c_*$ in~\eqref{eq:ISOE_local_epsilon_bound} to obtain
\begin{equation}
		M_{\mathrm{ISOE}}^{(0)}(c_*^-,t;\eta)
		\leq C\varepsilon^{-p}\eta^2
		\leq\frac{C}{\varepsilon}\eta^2.
	\label{eq:ISOE_final_local_bound}
\end{equation}

For $0<s=\alpha+\beta<1$, the CIM solution has a $z^{s-1}$ singularity, whereas the finite ISOE approximation is analytic at zero. If we first let $c\uparrow c_*$ and then let $\eta\to0^+$, Remark~\ref{rem:local-error} and~\eqref{eq:local_error_asymptotic} show that the local CIM integral is $O(\eta^{2s})$. The corresponding ISOE bound in~\eqref{eq:ISOE_final_local_bound} is $O(\varepsilon^{-p}\eta^2)$. The weaker bound with the factor $C/\varepsilon$ applies in a neighborhood that shrinks as $J$ increases.

This comparison describes how ISOE suppresses the singularity locally. To estimate the error for the original problem, we must also control the residuals of both kernels and the resolvent at the quadrature nodes used in the computation.

\section{Numerical experiments}
\label{sec:num}

We compare the errors of CIM and ISOE for a fixed number of contour nodes. For a prescribed accuracy, we also record the number of nodes and the CPU time each method requires. We consider a scalar problem (Section~\ref{sec:test-scalar}) and problems with nonsmooth initial data (Section~\ref{sec:test-initial}), a nonzero source term (Section~\ref{sec:test-source}), or an initial singularity (Section~\ref{sec:test-singular}). In Section~\ref{sec:test-3d}, we illustrate the use of ISOE in three dimensions.

Unless otherwise stated, we take $\Omega=(0,1)^d$ for $d=1,2,3$, set $t_0=0.1$, and let $T=\Lambda t_0$ with $\Lambda\ge1$. We set $\theta=0.6767$ and choose the remaining contour parameters as in~\cite{zhao2025}. Following Section~\ref{sec:parameters}, we use
\[
 M=6,\quad n=2,\quad \rho=1.5,\quad J=4,\quad \varepsilon=10^{-10}.
\]
The partition and the Gauss--Legendre node counts on the subintervals are the same for both kernels,
\[
 [0,1]\cup\bigcup_{j=1}^{4}[2^{j-1},2^j],\qquad
 (n_0,n_1,n_2,n_3,n_4)=(28,23,13,12,10).
\]
We discretize in space using piecewise linear Galerkin finite elements.

Let $N$ denote the number of contour nodes, $h$ the spatial mesh size, and $u_h^N$ the corresponding fully discrete solution. When the exact solution is available, we measure the error by
\begin{equation}
	\mathrm{Err}_{\tau}(N)
	:=
	\max_{t_0\leq t\leq T}
	\|u(\cdot,t)-u_h^N(\cdot,t)\|_{L^2(\Omega)}.
	\label{eq:numerical_error_exact}
\end{equation}
Otherwise, we compute a reference solution on the same spatial mesh using a sufficiently large number $N_{\mathrm{ref}}$ of contour nodes. We then define the error by
\begin{equation}
	\mathrm{Err}_{\tau}(N)
	:=
	\max_{t_0\leq t\leq T}
	\|u_h^{N_{\mathrm{ref}}}(\cdot,t)
	-u_h^N(\cdot,t)\|_{L^2(\Omega)}.
	\label{eq:numerical_error_reference}
\end{equation}
For scalar problems, we replace the $L^2(\Omega)$ norm in~\eqref{eq:numerical_error_exact} and~\eqref{eq:numerical_error_reference} by the absolute value. For a single target time, we evaluate the error at that time and omit the maximum.

Solving the frequency-domain linear systems accounts for most of the cost of contour integration. We therefore estimate the CPU time by
\[
T_{\mathrm{CPU}}
\approx
\sum_{k=0}^{N-1}T_{\mathrm{solve}}(z_k),
\]
where $T_{\mathrm{solve}}(z_k)$ is the time required to solve the linear system at contour node $z_k$.

We ran all experiments in MATLAB R2024a on a computer with an Intel\textsuperscript{\textregistered} Core\textsuperscript{TM} i7-13700 CPU running at 2.10~GHz.

\subsection{A scalar problem}
\label{sec:test-scalar}

\begin{example}
	\label{ex:scalar}
We set $A=1$ and consider the scalar initial value problem
	\begin{equation}
		\begin{cases}
			{}_0^CD_t^\beta u(t)+u(t)
			+\displaystyle\int_0^t
			\kappa_\alpha(t-s)u(s)\,\mathrm{d}s
			=f(t), & t>0,\\[2mm]
			u(0)=1.
		\end{cases}
		\label{eq:numerical_scalar}
	\end{equation}
We choose the source term
	\[
		f(t)={}1+\frac{3\sqrt{\pi}}{2}t
		+\frac{3\sqrt{\pi}}{2\Gamma(2-\beta)}
		t^{1-\beta}
		+\frac{t^\alpha}{\Gamma(\alpha+1)}
		+\frac{3\sqrt{\pi}}{2\Gamma(\alpha+2)}
		t^{\alpha+1}.
	\]
With this choice, the exact solution is
	\[
	u(t)=1+\frac{3\sqrt{\pi}}{2}t.
	\]
\end{example}

\begin{figure}[htbp]
	\centering
	\begin{minipage}[c]{0.45\textwidth}
	\captionsetup{type=figure}
		\centering
		\includegraphics[width=1\textwidth]{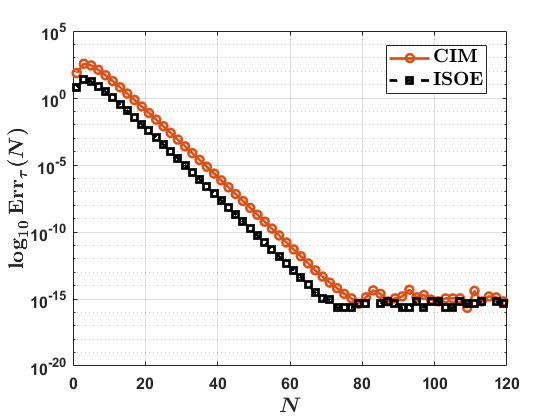}
\caption{CIM and ISOE errors for the scalar problem~\eqref{eq:numerical_scalar} ($t=0.7$, $\alpha=0.45$, $\beta=0.7$, $\Lambda=15$).}
		\label{fig:scalar_comparison}
	\end{minipage}
	\hfill
	\begin{minipage}[c]{0.45\textwidth}
	\captionsetup{type=figure}
		\centering
		\includegraphics[width=1\textwidth]{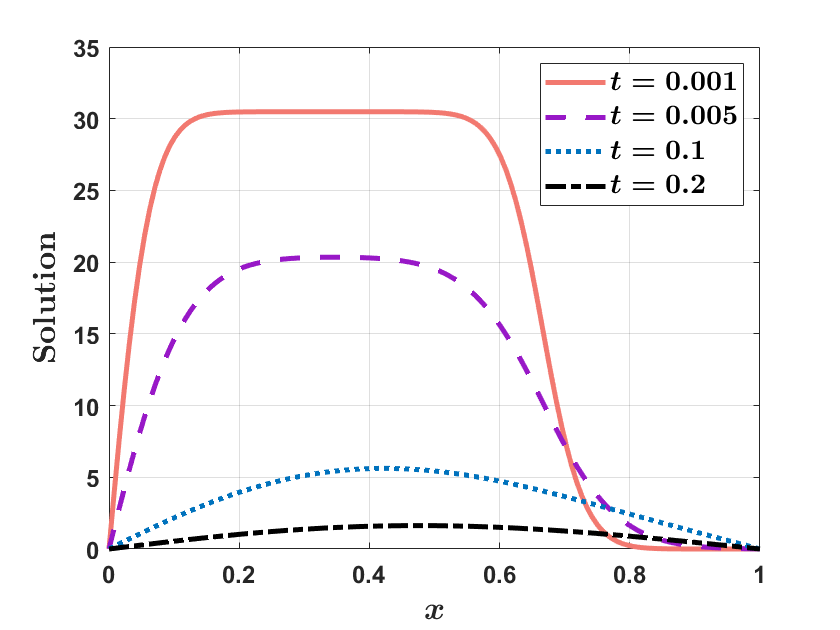}
\caption{Reference solutions at different times for the one-dimensional homogeneous problem with nonsmooth initial data~\eqref{eq:nonsmooth_initial_1d} ($\alpha=0.6$, $\beta=0.75$, $h=2^{-7}$, $t_0=0.001$, $\Lambda=1000$).}
		\label{fig:nonsmooth_solution_1d}
	\end{minipage}
	\hfill
\end{figure}

The scalar problem~\eqref{eq:numerical_scalar} in Example~\ref{ex:scalar} isolates the time discretization error. Figure~\ref{fig:scalar_comparison} shows how this error varies with $N$ for $t=0.7$, $\alpha=0.45$, $\beta=0.7$, and $\Lambda=15$.

The nearly parallel curves in the semilogarithmic plot show that both errors decay exponentially with $N$. Thus, ISOE retains the spectral convergence of CIM. For a given $N$, ISOE generally yields a smaller error until roundoff dominates. By $N\approx72$, the ISOE error is of order $10^{-15}$. Both curves then level off.

\subsection{Homogeneous problems with nonsmooth initial data in one and two dimensions}
\label{sec:test-initial}

\begin{example}
	\label{ex:nonsmooth_initial}
We consider the homogeneous problem~\eqref{eq:model} with $f\equiv0$. In one dimension, we set
	\begin{equation}
		u_0(x)=\pi^3\chi_{(0,2/3]}(x).
		\label{eq:nonsmooth_initial_1d}
	\end{equation}
In two dimensions, we set
	\begin{equation}
		u_0(x,y)
		=\chi_{(1/2,1)\times(0,1)}(x,y),
		\label{eq:nonsmooth_initial_2d}
	\end{equation}
where $\chi_D$ denotes the indicator function of $D$.
\end{example}

The $L^2(\Omega)$ initial data in~\eqref{eq:nonsmooth_initial_1d} and~\eqref{eq:nonsmooth_initial_2d} have interior jumps, allowing us to assess the accuracy and efficiency of both methods for data of low regularity. We compute the reference solutions with $N_{\mathrm{ref}}=200$ and $h_{\mathrm{ref}}=2^{-7}$. To resolve the early evolution, we take $t_0=0.001$ and $\Lambda=1000$.

\begin{figure}[htbp]
	\centering
	\begin{subfigure}[c]{0.45\textwidth}
		\centering
		\includegraphics[width=\linewidth]{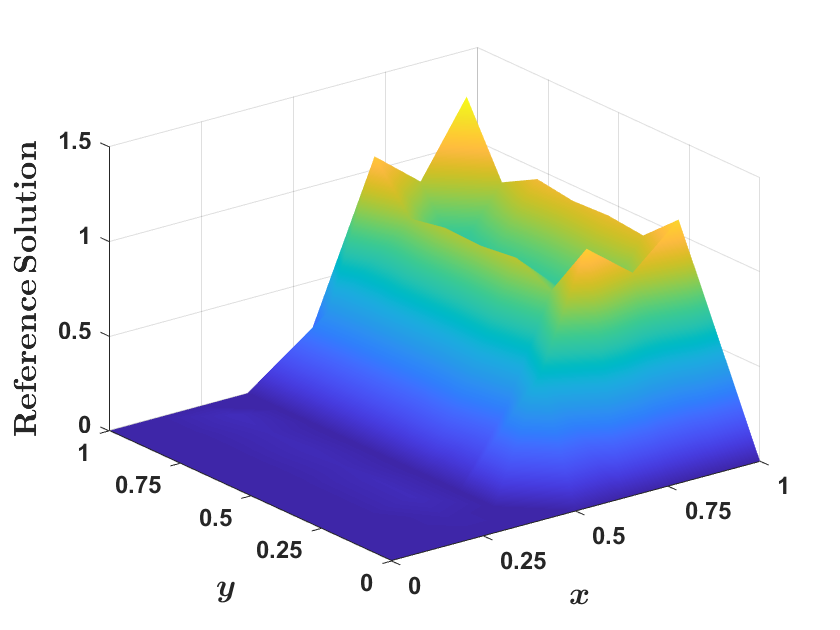}
		\caption{$t=0.001$}\label{fig:initial-t001}
	\end{subfigure}
	\hfill
	\begin{subfigure}[c]{0.45\textwidth}
		\centering
		\includegraphics[width=\linewidth]{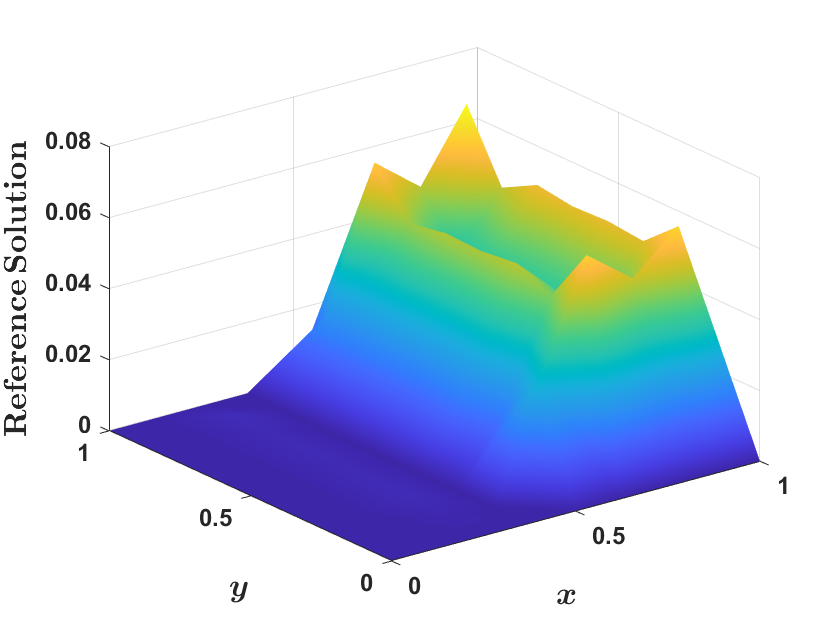}
		\caption{$t=0.02$}\label{fig:initial-t02}
	\end{subfigure}
	\hfill
	\begin{subfigure}[c]{0.45\textwidth}
		\centering
		\includegraphics[width=\linewidth]{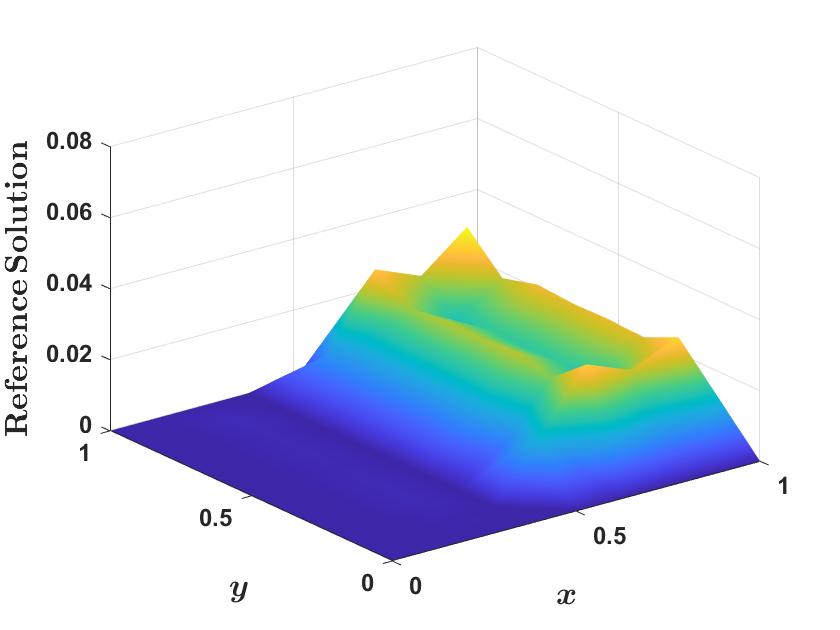}
		\caption{$t=0.04$}\label{fig:initial-t04}
	\end{subfigure}
	\hfill
	\begin{subfigure}[c]{0.45\textwidth}
		\centering
		\includegraphics[width=\linewidth]{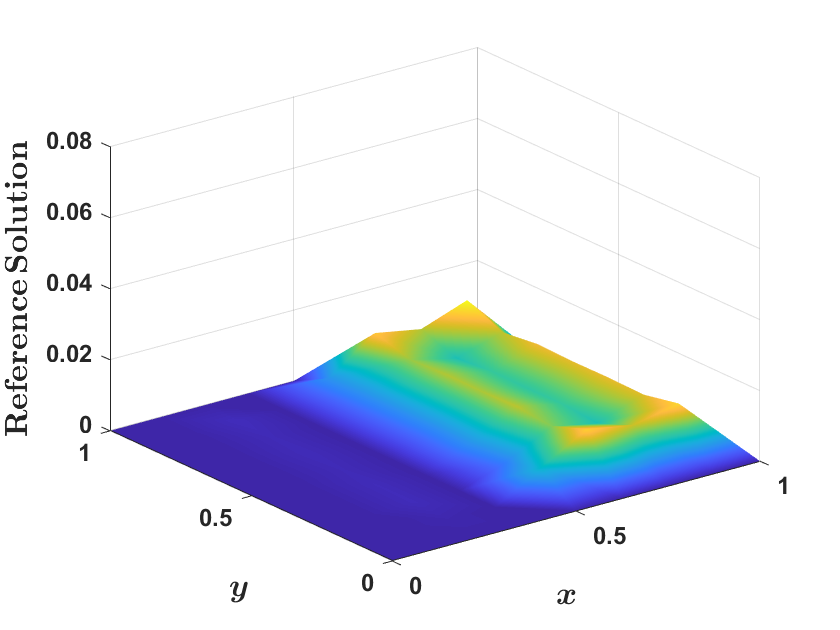}
		\caption{$t=0.1$}\label{fig:initial-t1}
	\end{subfigure}
\caption{Reference solutions at different times for the two-dimensional homogeneous problem with nonsmooth initial data~\eqref{eq:nonsmooth_initial_2d} ($\alpha=0.6$, $\beta=0.75$, $t_0=0.001$, $\Lambda=1000$).}
\label{fig:nonsmooth_solution_2d}
\end{figure}

Figures~\ref{fig:nonsmooth_solution_1d} and~\ref{fig:nonsmooth_solution_2d} show sharp transitions near the jumps in the initial data in one and two dimensions, respectively. The sequence in Fig.~\ref{fig:nonsmooth_solution_2d}\subref{fig:initial-t001}, \subref{fig:initial-t02}, \subref{fig:initial-t04}, and~\subref{fig:initial-t1} shows how diffusion gradually smooths these transitions and lowers the peak.

\begin{figure}[htbp]
	\centering
	\begin{minipage}[c]{0.45\textwidth}
	\captionsetup{type=figure}
		\centering
		\includegraphics[width=1\textwidth]{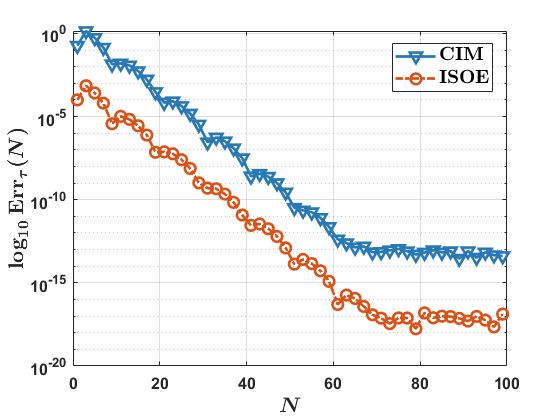}
\caption{CIM and ISOE errors for the one-dimensional homogeneous problem with nonsmooth initial data~\eqref{eq:nonsmooth_initial_1d} ($h=2^{-7}$, $\Lambda=10$, $t=0.4$, $\alpha=0.6$, $\beta=0.75$).}
		\label{fig:nonsmooth_error}
	\end{minipage}
	\hfill
	\begin{minipage}[c]{0.45\textwidth}
	\captionsetup{type=figure}
			\centering
		\includegraphics[width=\linewidth]{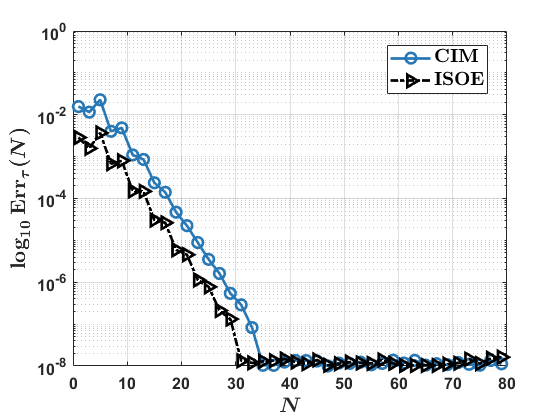}
\caption{CIM and ISOE errors for the one-dimensional inhomogeneous problem with source~\eqref{eq:zero_initial_source_1d} ($t=1$, $\alpha=0.85$, $\beta=0.7$, $\Lambda=20$, $h=2^{-9}$).}
		\label{fig:zero_initial_error}
	\end{minipage}
	\hfill
\end{figure}

Figure~\ref{fig:nonsmooth_error} shows that ISOE converges spectrally in one dimension despite the jumps in the initial data. For a given $N$, the ISOE error is generally smaller than the CIM error, sometimes by $3$ to $4$ orders of magnitude. Very small errors indicate only how closely the numerical solution agrees with the reference solution. In both dimensions, ISOE achieves the same accuracy as CIM with fewer contour nodes for all tested combinations of $\alpha$, $\beta$, and $\Lambda$ (Tables~\ref{tab:nonsmooth_nodes_1d} and~\ref{tab:nonsmooth_nodes_2d}).
For example, in one dimension with $\Lambda=500$ and $(\alpha,\beta)=(0.4,0.7)$, CIM requires $85$ nodes and ISOE requires $63$ to reach an error of $10^{-12}$. In two dimensions with $\Lambda=150$ and $(\alpha,\beta)=(0.9,0.4)$, CIM requires $91$ nodes and ISOE requires $71$ to reach an error of $10^{-6}$.

 \begin{table}[!ht]
	\centering
\caption{Number $N$ of contour nodes for the one-dimensional homogeneous problem with initial data~\eqref{eq:nonsmooth_initial_1d} ($h=2^{-7}$, $t=1$).}
	\label{tab:nonsmooth_nodes_1d}
		\small
		\begin{tabular}{c|c|cccc}
			\Xhline{1.5pt}
			~ & ~ & \multicolumn{2}{c}{$\mathrm{Err}_\tau(N)=10^{-8}$} &\multicolumn{2}{c}{$\mathrm{Err}_\tau(N)=10^{-12}$} \\
			\Xcline{3-6}{0.5pt}
			~ & $(\alpha,\,\beta)$ & CIM & ISOE & CIM & ISOE \\
			\Xcline{1-6}{0.5pt}
			~ & $(0.1,\,0.5)$
			& 40& 28
			& 60& 43
			\\
			\multirow{-2}{*}{$\Lambda=10$} & $(0.5,\,0.1)$
			& 40& 27
			& 61& 38
			\\
			~ & $(0.2,\,0.4)$
			& 52& 41
			& 77& 60
			\\
			\multirow{-2}{*}{$\Lambda=200$} & $(0.3,\,0.5)$
			& 52& 41
			& 82& 62
			\\
			~ & $(0.1,\,0.7)$
			& 54& 38
			& 80& 61
			\\
			\multirow{-2}{*}{$\Lambda=300$} & $(0.6,\,0.8)$
			& 56& 39
			& 80& 56
			\\
			~ & $(0.3,\,0.9)$
			& 53& 38
			& 85& 69
			\\
			\multirow{-2}{*}{$\Lambda=500$} & $(0.4,\,0.7)$
			& 58& 39
			& 85& 63
			\\
			\Xhline{1.5pt}
	\end{tabular}
\end{table}

\begin{table}[!ht]
	\centering
\caption{Number $N$ of contour nodes for the two-dimensional homogeneous problem with initial data~\eqref{eq:nonsmooth_initial_2d} ($h=2^{-6}$, $t=0.8$).}
	\label{tab:nonsmooth_nodes_2d}
		\small
		\begin{tabular}{c|c|cccc}
			\Xhline{1.5pt}
			~ & ~ & \multicolumn{2}{c}{$\mathrm{Err}_\tau(N)=10^{-4}$} &\multicolumn{2}{c}{$\mathrm{Err}_\tau(N)=10^{-6}$} \\
			\Xcline{3-6}{0.5pt}
			~ & $(\alpha,\,\beta)$ & CIM & ISOE & CIM & ISOE \\
			\Xcline{1-6}{0.5pt}
			~ & $(0.3,\,0.7)$
			& 58& 46
			& 78& 61
			\\
			\multirow{-2}{*}{$\Lambda=10$} & $(0.2,\,0.1)$
			& 57& 44
			& 77& 57
			\\
			~ & $(0.5,\,0.3)$
			& 63& 47
			& 82& 62
			\\
			\multirow{-2}{*}{$\Lambda=50$} & $(0.7,\,0.2)$
			& 65& 47
			& 86& 62
			\\
			~ & $(0.1,\,0.6)$
			& 70& 52
			& 89& 66
			\\
			\multirow{-2}{*}{$\Lambda=100$} & $(0.3,\,0.8)$
			& 69& 51
			& 86& 67
			\\
			~ & $(0.4,\,0.9)$
			& 70& 55
			& 89& 68
			\\
			\multirow{-2}{*}{$\Lambda=150$} & $(0.9,\,0.4)$
			& 72& 56
			& 91& 71
			\\
			\Xhline{1.5pt}
	\end{tabular}
\end{table}

Each contour node requires the solution of one independent linear system in the frequency domain. If the two methods have comparable costs per node, using fewer nodes reduces the total solution time.

\subsection{Inhomogeneous problems with zero initial data in one and two dimensions}
\label{sec:test-source}

\begin{example}
	\label{ex:zero_initial}
We consider the inhomogeneous problem with zero initial data $u_0\equiv0$. In one dimension, we choose the source term
	\begin{equation}
%		\begin{aligned}
			f(x,t)={}
			\frac{t^{1-\beta}}{\Gamma(2-\beta)}
			x^3(1-x)
			+(12x^2-6x)
			\left(
			t+\frac{t^{\alpha+1}}{\Gamma(\alpha+2)}
			\right),
%		\end{aligned}
		\label{eq:zero_initial_source_1d}
	\end{equation}
which gives the exact solution
	\[
	u(x,t)=tx^3(1-x).
	\]
In two dimensions, we take the constant source term
	\begin{equation}
		f(x,y,t)=1.
		\label{eq:zero_initial_source_2d}
	\end{equation}
\end{example}

In Example~\ref{ex:nonsmooth_initial}, the solution evolves from the initial data. In Example~\ref{ex:zero_initial}, the source term alone drives the evolution. Equations~\eqref{eq:zero_initial_source_1d} and~\eqref{eq:zero_initial_source_2d} specify the source terms in one and two dimensions, respectively. For the two-dimensional problem, we compute the reference solution with $N_{\mathrm{ref}}=200$ and $h_{\mathrm{ref}}=2^{-7}$.

In one dimension, the errors of both methods decrease rapidly as $N$ increases and level off near $10^{-8}$ (Fig.~\ref{fig:zero_initial_error}). ISOE reaches a given accuracy with fewer nodes. The fractional orders and contour parameters used in this figure do not satisfy the sufficient condition on the strip width in Section~\ref{sec:pre}, so this observation is purely numerical. Tables~\ref{tab:zero_initial_nodes_1d} and~\ref{tab:zero_initial_nodes_2d} show that ISOE requires fewer nodes than CIM in both dimensions for the tested values of $\alpha$, $\beta$, and $\Lambda$.
For example, in two dimensions with $\Lambda=150$ and $(\alpha,\beta)=(0.9,0.4)$, CIM requires $99$ nodes and ISOE requires $76$ to reach an error of $10^{-6}$.
Figure~\ref{fig:zero_initial_cpu} compares CPU times for the two-dimensional problem with $\Lambda=30$ and $(\alpha,\beta)=(0.85,0.25)$. ISOE takes less CPU time than CIM at every accuracy level tested. These results show that ISOE can also reduce the cost of solving inhomogeneous problems with zero initial data while maintaining high accuracy.

  \begingroup
\setlength{\intextsep}{7pt}
  \begin{figure}[H]
  \captionsetup{font=small}
	\centering
	\begin{minipage}[c]{0.45\textwidth}
	\captionsetup{type=figure}
	\centering
	\includegraphics[width=1\textwidth]{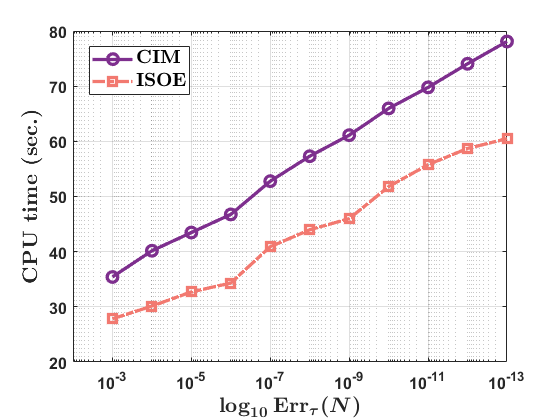}
\caption{CPU times for the two methods to attain different accuracies for the two-dimensional inhomogeneous problem with source~\eqref{eq:zero_initial_source_2d} ($\alpha=0.85$, $\beta=0.25$, $t=2$, $\Lambda=30$, $h=2^{-6}$).}
	\label{fig:zero_initial_cpu}
	\end{minipage}
	\hfill
	\begin{minipage}[c]{0.45\textwidth}
	\captionsetup{type=figure}
		\centering
		\includegraphics[width=\linewidth]{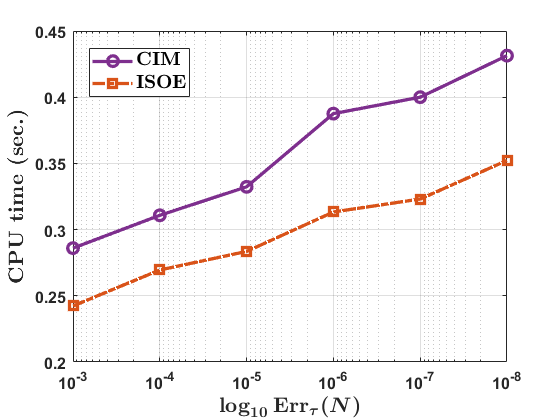}
\caption{CPU times for the two methods to attain different accuracies for the one-dimensional inhomogeneous problem with nonsmooth solution~\eqref{eq:nonsmooth_exact_solution} ($t=0.5$, $\Lambda=200$, $h=2^{-10}$, $\alpha=0.6$, $\beta=0.8$).}
        \label{fig:nonsmooth_solution_cpu}
	\end{minipage}
\end{figure}
 \begin{table}[H]
 \captionsetup{font=small}
	\centering
\caption{Number $N$ of contour nodes for the one-dimensional inhomogeneous problem with source~\eqref{eq:zero_initial_source_1d} ($h=2^{-9}$, $t=0.8$).}
	\label{tab:zero_initial_nodes_1d}
		\small
		\begin{tabular}{c|c|cccc}
			\Xhline{1.5pt}
			~ & ~ & \multicolumn{2}{c}{$\mathrm{Err}_\tau(N)=10^{-4}$} &\multicolumn{2}{c}{$\mathrm{Err}_\tau(N)=10^{-7}$} \\
			\Xcline{3-6}{0.5pt}
			~ & $(\alpha,\,\beta)$ & CIM & ISOE  & CIM & ISOE \\
			\Xcline{1-6}{0.5pt}
			~ & $(0.1,\,0.5)$
			& 19& 14
			& 28& 22
			\\
			\multirow{-2}{*}{$\Lambda=10$} & $(0.5,\,0.1)$
			& 19& 15
			& 26& 21
			\\
			~ & $(0.2,\,0.4)$
			& 25& 18
			& 35& 26
			\\
			\multirow{-2}{*}{$\Lambda=200$} & $(0.3,\,0.5)$
			& 26& 20
			& 36& 27
			\\
			~ & $(0.1,\,0.7)$
			& 27& 20
			& 38& 27
			\\
			\multirow{-2}{*}{$\Lambda=300$} & $(0.6,\,0.8)$
			& 28& 22
			& 38& 29
			\\
			~ & $(0.3,\,0.9)$
			& 31& 24
			& 41& 31
			\\
			\multirow{-2}{*}{$\Lambda=500$} & $(0.4,\,0.7)$
			& 31& 23
			& 38& 31
			\\
			\Xhline{1.5pt}
	\end{tabular}
\end{table}

\begin{table}[H]
\captionsetup{font=small}
	\centering
\caption{Number $N$ of contour nodes for the two-dimensional inhomogeneous problem with source~\eqref{eq:zero_initial_source_2d} ($h=2^{-6}$, $t=0.5$).}
\label{tab:zero_initial_nodes_2d}
		\small
		\begin{tabular}{c|c|cccc}
			\Xhline{1.5pt}
			~ & ~ & \multicolumn{2}{c}{$\mathrm{Err}_\tau(N)=10^{-4}$} &\multicolumn{2}{c}{$\mathrm{Err}_\tau(N)=10^{-6}$} \\
			\Xcline{3-6}{0.5pt}
			~ & $(\alpha,\,\beta)$ & CIM & ISOE & CIM & ISOE \\
			\Xcline{1-6}{0.5pt}
			~ & $(0.3,\,0.7)$
			& 59& 47
			& 81& 64
			\\
			\multirow{-2}{*}{$\Lambda=10$} & $(0.2,\,0.1)$
			& 62& 49
			& 84& 66
			\\
			~ & $(0.5,\,0.3)$
			& 65& 49
			& 86& 67
			\\
			\multirow{-2}{*}{$\Lambda=50$} & $(0.7,\,0.2)$
			& 69& 52
			& 90& 69
			\\
			~ & $(0.1,\,0.6)$
			& 70& 52
			& 93& 71
			\\
			\multirow{-2}{*}{$\Lambda=100$} & $(0.3,\,0.8)$
			& 72& 54
			& 95& 73
			\\
			~ & $(0.4,\,0.9)$
			& 74& 56
			& 97& 74
			\\
			\multirow{-2}{*}{$\Lambda=150$} & $(0.9,\,0.4)$
			& 75& 59
			& 99& 76
			\\
			\Xhline{1.5pt}
	\end{tabular}
\end{table}
\endgroup

\subsection{A one-dimensional inhomogeneous problem with a nonsmooth solution}
\label{sec:test-singular}

To test ISOE for a problem with nonhomogeneous Dirichlet data and an initial singularity, we impose $u(0,t)=u(1,t)=1$ and $u(x,0)=1$. The substitution $v=u-1$ yields a problem with homogeneous boundary conditions and zero initial data. We can therefore apply ISOE directly.

\begin{example}
	\label{ex:nonsmooth_solution}

We consider the one-dimensional problem~\eqref{eq:model} with the nonhomogeneous Dirichlet conditions specified above. We choose the exact solution
	\begin{equation}
		u(x,t)=1+t^{1/6}x^3(1-x).
		\label{eq:nonsmooth_exact_solution}
	\end{equation}
Then $u(x,0)=1$, so the transformed unknown $v=u-1$ satisfies $v(x,0)=0$. The corresponding source term is
	\begin{equation}
			f(x,t)={}
			\frac{\Gamma(7/6)}
			{\Gamma(7/6-\beta)}
			x^3(1-x)t^{1/6-\beta}
			+(12x^2-6x)
			\left(
			t^{1/6}
			+\frac{\Gamma(7/6)}
			{\Gamma(\alpha+7/6)}
			t^{\alpha+1/6}
			\right).
		\label{eq:nonsmooth_solution_source}
	\end{equation}
The Laplace transform of~\eqref{eq:nonsmooth_solution_source} is
	\[
		\widehat{f}(x,z)
		=\Gamma(7/6)\Big[
		x^3(1-x)z^{\beta-7/6}
		+(12x^2-6x)
		\bigl(z^{-7/6}+z^{-\alpha-7/6}\bigr)
		\Big].
	\]
\end{example}

Differentiating~\eqref{eq:nonsmooth_exact_solution} with respect to time gives
\[
\partial_t u(x,t)
=\frac16t^{-5/6}x^3(1-x).
\]
Thus, the time derivative has a strong singularity as $t\to0^+$. This example allows us to assess how ISOE performs when the solution has low temporal regularity.

 \begin{table}[!ht]
	\centering
\caption{Number $N$ of contour nodes required by the two methods to attain $\mathrm{Err}_{\tau}(N)=10^{-7}$ for the one-dimensional inhomogeneous problem with nonsmooth solution~\eqref{eq:nonsmooth_exact_solution} ($h=2^{-10}$, $t=0.5$).}
\label{tab:nonsmooth_solution_nodes}
\small\setlength{\tabcolsep}{3.5pt}
		\begin{tabular}{c|cccccccc}
			\Xhline{1.5pt}
			~ & \multicolumn{2}{c}{$\Lambda=10$} &\multicolumn{2}{c}{$\Lambda=200$} & \multicolumn{2}{c}{$\Lambda=300$} &\multicolumn{2}{c}{$\Lambda=500$}\\
			\Xcline{2-9}{0.5pt}
Method & \multicolumn{2}{c}{$(\alpha,\,\beta)$} & \multicolumn{2}{c}{$(\alpha,\,\beta)$} & \multicolumn{2}{c}{$(\alpha,\,\beta)$} & \multicolumn{2}{c}{$(\alpha,\,\beta)$}\\
			~ & $(0.1,\,0.5)$ & $(0.5,\,0.1)$ & $(0.2,\,0.4)$ & $(0.3,\,0.5)$ &$(0.1,\,0.7)$&$(0.6,\,0.8)$&$(0.3,\,0.9)$& $(0.4,\,0.7)$ \\
			\Xcline{1-9}{0.5pt}
			CIM & 35 & 33 & 40 & 41 & 41 & 39 & 43 & 45 \\
			ISOE & 28 & 27 & 31 & 34 & 32 & 31 & 35 & 36 \\
			\Xhline{1.5pt}
	\end{tabular}
\end{table}

In Example~\ref{ex:nonsmooth_solution}, the errors of both methods decrease rapidly as $N$ increases. ISOE generally yields a smaller error until the spatial discretization error dominates. For the parameters tested, ISOE attains each prescribed accuracy with less CPU time (Fig.~\ref{fig:nonsmooth_solution_cpu}) and fewer contour nodes (Table~\ref{tab:nonsmooth_solution_nodes}) than CIM.

\subsection{Numerical simulation of a three-dimensional subdiffusion problem}
\label{sec:test-3d}

\begin{example}
	\label{ex:three_dimensional}
To assess the applicability of ISOE in higher dimensions, we consider the three-dimensional subdiffusion problem
	\begin{equation}
		\begin{cases}
			{}_0^CD_t^\beta u(\boldsymbol{x},t)
			-\Delta u(\boldsymbol{x},t)
			=f(\boldsymbol{x},t),
			&(\boldsymbol{x},t)\in\Omega\times(0,T],\\
			u(\boldsymbol{x},t)=0,
			&(\boldsymbol{x},t)\in\partial\Omega\times(0,T],\\
			u(\boldsymbol{x},0)=0,
			&\boldsymbol{x}\in\Omega,
		\end{cases}
		\label{eq:three_dimensional_subdiffusion}
	\end{equation}
where $\Omega=(0,1)^3$, $\boldsymbol{x}=(x,y,z)$, $0<\beta<1$, and the source term is $f(\boldsymbol{x},t)\equiv1$.
\end{example}
In~\eqref{eq:three_dimensional_subdiffusion}, the memory convolution term is absent and the initial data are zero. Since $z$ denotes a spatial coordinate, we use $\zeta$ for the Laplace variable. As in~\eqref{eq:isoe-freq}, we solve the following system at each contour node
\[
 \bigl(\zeta Q_\beta^{n,M}(J,\zeta)I+A_h\bigr)
 \widehat u_{h,\mathrm{ISOE}}(\zeta)=\frac{P_h\mathbf 1}{\zeta},
\]
where $\mathbf 1$ denotes the spatially constant function. We then use~\eqref{eq:isoe-semi} to evaluate the numerical solution at each target time.
In Example~\ref{ex:three_dimensional}, we use a spatial mesh of size $h=2^{-5}$ and $N=80$ contour nodes. We set the final time to $T=5$ and take $\Lambda=50$.

\begin{figure}[H]
	\centering
\includegraphics[width=0.90\textwidth]{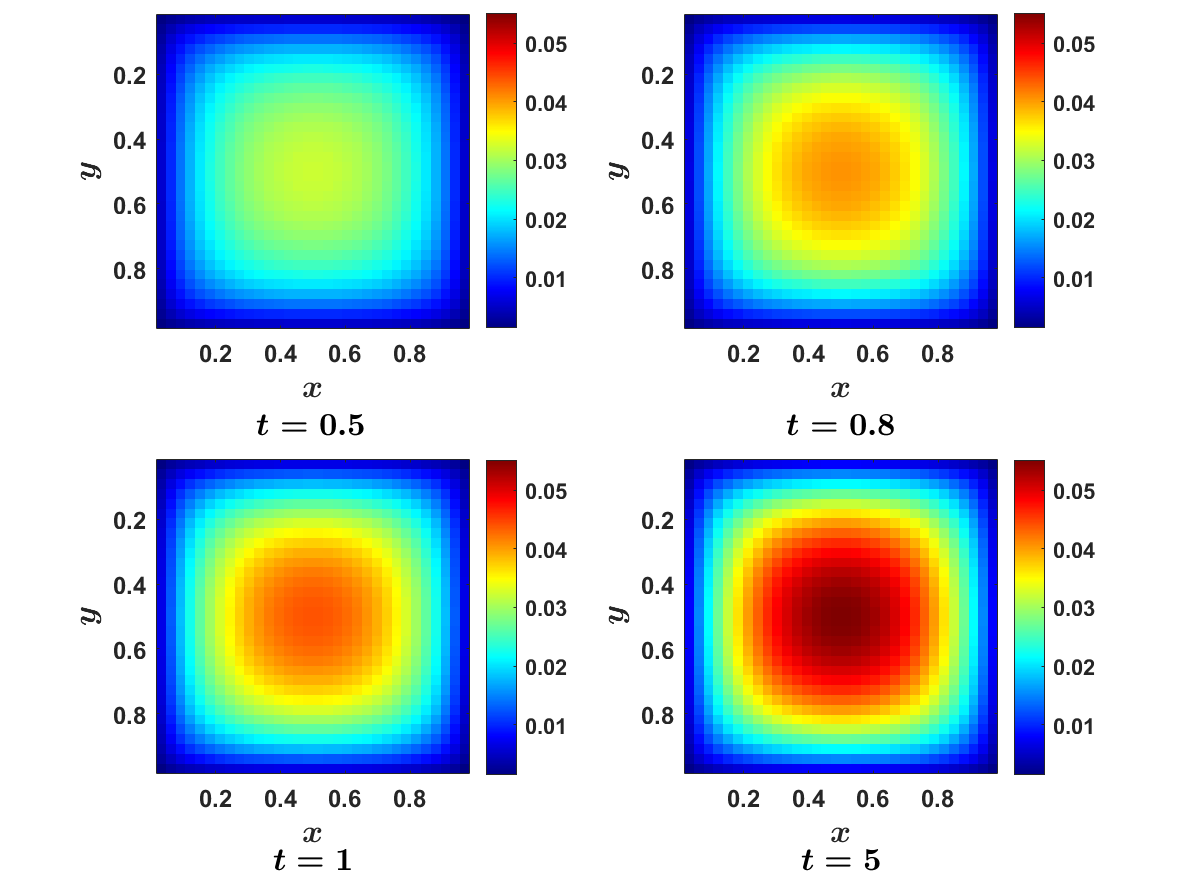}\caption{ISOE solution of the three-dimensional subdiffusion problem~\eqref{eq:three_dimensional_subdiffusion} on the cross-section $z=0.5$ ($\beta=0.5$, $h=2^{-5}$, $N=80$, $T=5$, $\Lambda=50$).}
	\label{fig:three_dimensional_solution}
\end{figure}

Figure~\ref{fig:three_dimensional_solution} shows the spatial distribution of the numerical solution for $\beta=0.5$ on the cross-section $z=0.5$ at $t=0.5,\,0.8,\,1,\,5$.

At all four times, Fig.~\ref{fig:three_dimensional_solution} shows a symmetric region of high solution values near the center of the cross-section. The values decrease toward the boundary. Over time, the central region expands and the peak rises, while the solution remains symmetric.
\section{Conclusions}
\label{sec:conclusion}

We have developed an improved sum-of-exponentials (ISOE) method for solving time-fractional integro-differential equations with nonsmooth initial data or solutions of low regularity. Starting from an integral representation of power functions, we constructed rational approximations to $z^{\beta-1}$ and $z^{-\alpha}$ in the Laplace domain. Incorporating these approximations into contour integration preserves the ability to evaluate the solution independently at each target time.

For a fixed argument of the power function, the truncation error bound decays doubly exponentially in $J$, and the quadrature error bound on each subinterval decays exponentially in $n_j$. By choosing a separate Bernstein ellipse for each subinterval, we derived criteria for selecting the truncation parameter and the local quadrature orders. This analysis also explains why fewer nodes suffice on subintervals farther from the origin. In Section~\ref{sec:CIM_ISOE_comparison}, we analyzed the scalar problem with a nonzero initial value under the assumptions that the Laplace transform of the source is analytic at the origin and $0<\alpha+\beta<1$. For any fixed finite kernel approximation, we showed that the transformed ISOE solution is analytic at the origin. As a neighborhood of the origin shrinks, its contribution to the integral along the upper boundary of the strip decays faster for ISOE than for CIM.

The numerical results show spectral convergence of ISOE in time over the range of node counts for which the error decreases. In the one- and two-dimensional examples, ISOE attains the same accuracy as CIM with fewer contour nodes. In the tests for which we report timings, ISOE also requires less CPU time to solve the frequency-domain linear systems. The three-dimensional subdiffusion example illustrates the spatial distribution of the numerical solution at different times. In future work, we will study how kernel approximation, contour quadrature, and spatial discretization jointly affect the solution error and explore ways to accelerate the method using barycentric Lagrange interpolation.

\section{Declaration of Generative AI Use}

A large language model was used to assist with language editing and the refinement of mathematical exposition, while all original research ideas and scientific contributions are the authors' own.

\end{document}